\documentclass[preprint,3p]{elsarticle}
\usepackage[T1]{fontenc}
\usepackage[utf8]{inputenc}
\usepackage{amsmath,amsthm,amssymb,mathtools}
\usepackage{newtxtext,newtxmath}
\usepackage{microtype,booktabs,tabularx,enumitem,needspace}
\usepackage[hidelinks,bookmarksnumbered]{hyperref}
\usepackage{bookmark}
\biboptions{numbers,sort&compress}
\numberwithin{equation}{section}
\newtheorem{theorem}{Theorem}[section]
\newtheorem{lemma}[theorem]{Lemma}
\newtheorem{corollary}[theorem]{Corollary}
\newtheorem{proposition}[theorem]{Proposition}
\setlist{topsep=4pt plus 1pt,itemsep=2pt,parsep=0pt,leftmargin=2em}
\setlist[enumerate]{label=(\arabic*)}
\newcommand{\stephead}[1]{\par\addvspace{.45\baselineskip}\noindent\textit{#1}\enspace\ignorespaces}
\newcolumntype{L}{>{\raggedright\arraybackslash}X}
\makeatletter
\let\ps@pprintTitle\ps@plain
\makeatother
\begin{document}
\begin{frontmatter}
\title{Packing maximal matchings in regular graphs\\
and the degree-six case of the Total Coloring Conjecture}

\author[affil1]{Enqiang Zhu}
\ead{zhuenqiang@gzhu.edu.cn}

\author[affil1]{Rongjin Su}
\ead{rongjinsu@outlook.com}

\author[affil2]{Chanjuan Liu\corref{cor1}}
\ead{chanjuanliu@dlut.edu.cn}
\cortext[cor1]{Corresponding author}

\affiliation[affil1]{organization={Institute of Computing Science and Technology, Guangzhou University}, city={Guangzhou}, postcode={510555},  country={China}}
\affiliation[affil2]{organization={School of Computer Science and Technology, Dalian University of Technology}, city={Dalian}, postcode={116024},  country={China}}

\begin{abstract}
We investigate how many edge-disjoint maximal matchings a regular graph admits under the condition that each vertex is left unmatched by at most one of them. Every $r$-regular graph with $r\ge6$ and clique number at most $s$, where $s\ge2$, admits $1+\lfloor(r+1)/(3-1/s)\rfloor$ such matchings. For six-regular graphs, we improve this bound to four, regardless of their clique number. In both cases, the matchings can be chosen to maximize their total size among all families of the same number of edge-disjoint matchings satisfying the same vertex condition, even when maximality of the matchings is not required. We establish a weighted criterion for independent
transversals and apply it to determine which components to match and which vertices to leave unmatched. We also prove that, for every graph $G$ of maximum degree $\Delta\ge3$ containing a clique $C$ of order $\Delta$, every proper total coloring of $G-C$ with $\Delta+2$ colors extends to $G$.
Combining the packing theorem for six-regular graphs with this extension lemma, a clique exchange and a recoloring procedure, we give a computer-free proof of the degree-six case of the Total Coloring Conjecture.
\end{abstract}

\begin{keyword}
Total coloring \sep Regular graph \sep
Maximal matching \sep Matching packing \sep Independent transversal
\end{keyword}
\end{frontmatter}

\section{Introduction}\label{sec:Introdu}

In a proper total coloring of a graph $G$, the edges of
each color form a matching. A vertex can receive that color
only if the corresponding matching leaves it unmatched.
We begin with a family of edge-disjoint matchings and assign
a distinct color to each matching. The aim is to extend each
color to \emph{all} vertices left unmatched by the corresponding
matching while retaining sufficient flexibility to complete
the total coloring.

All graphs are finite and simple unless otherwise stated.
For a graph $G$, let $d_G(v)$ denote the degree of a vertex
$v$, $\Delta(G)$ the maximum degree of $G$, and $\omega(G)$
its clique number. When the graph is clear from the context,
we write $\Delta$ for $\Delta(G)$. Let $N_G(v)$ and $N_G[v]$
denote the open and closed neighborhoods of $v$, respectively,
where $N_G[v]=N_G(v)\cup\{v\}$. For $B\subseteq V(G)$, let
$N_G(B)=\bigcup_{v\in B}N_G(v)$.

A \emph{proper total coloring} of a graph $G$ assigns colors
to its vertices and edges so that any two adjacent vertices,
any two adjacent edges, and any incident vertex and edge
receive distinct colors. The \emph{total chromatic number}
$\chi''(G)$ is the minimum number of colors required for a
proper total coloring of $G$. Since a vertex of maximum
degree and its incident edges must receive pairwise distinct
colors, $\chi''(G)\ge\Delta+1$. Behzad~\cite{Behzad} and
Vizing~\cite{Vizing} independently proposed the
\emph{Total Coloring Conjecture}, which asserts that
\[
    \chi''(G)\le \Delta+2.
\]
Molloy and Reed~\cite{MR} proved that $\chi''(G)-\Delta$
is bounded by an absolute constant. We investigate how the structure of the matching color
classes can be used to establish the conjectured upper
bound $\Delta+2$, with particular emphasis on the case
$\Delta=6$. 

\subsection{Maximal matchings of maximum total size}

For a matching $M$ in a graph $G$, let $D(M)$ denote the set
of vertices left unmatched by $M$. The matching $M$ is maximal
in $G$ if and only if $D(M)$ is independent in $G$, in which
case all edges of $M$ and all vertices of $D(M)$ can be
assigned the same color.

A family $(M_1,\ldots,M_p)$ of pairwise edge-disjoint
matchings is called an \emph{admissible packing} if the sets
$D(M_1),\ldots,D(M_p)$ are pairwise disjoint. Such a packing
is \emph{maximal} if each $M_i$ is maximal in $G$. For fixed
$p$, we seek a maximal packing whose total size
$\sum_{i=1}^{p}|M_i|$ is maximum among all admissible
packings of $p$ matchings. Our first theorem shows that, for a range of values of $p$
determined by the degree and clique number of a regular
graph $G$, imposing maximality on each matching does not
reduce the maximum total size.

\Needspace{4\baselineskip}
\begin{theorem}\label{thm:pmaxpack}
Let $r\ge6$ and $s\ge2$ be integers. Every $r$-regular
graph $G$ with $\omega(G)\le s$ admits a maximal packing of
\[
    p=1+\left\lfloor\frac{r+1}{3-1/s}\right\rfloor
\]
matchings whose total size is maximum among all admissible
packings of $p$ matchings.
\end{theorem}

Taking \(s\) sufficiently large in Theorem~\ref{thm:pmaxpack} yields a maximal packing of \(1+\lfloor(r+1)/3\rfloor\) matchings with maximum total size among all admissible packings of the same length, without any restriction on the clique number of \(G\).
For triangle-free graphs,
taking $s=2$ yields $1+\lfloor 2(r+1)/5\rfloor$ matchings. When $r=6$, even the latter bound guarantees only three
matchings. By allowing additional choices for the unmatched
vertex of a component of order five, we improve this bound
to four for all six-regular graphs, regardless of their
clique number.

\Needspace{4\baselineskip}
\begin{theorem}\label{thm:sixfourpack}
Every six-regular graph admits a maximal packing of four matchings whose
total size is maximum among all admissible packings of four matchings.
\end{theorem}

\subsection{Total coloring}
Rosenfeld~\cite{Ros} and Vijayaditya~\cite{Vij} established
the Total Coloring Conjecture for graphs of maximum degree
three. Kostochka~\cite{K4,K5} proved the conjecture for
graphs of maximum degree four and five. In a recent preprint,
Zhu~\cite[Theorem~1.1]{Eqzplanar} proved that every maximal
planar graph of maximum degree at most six admits a proper
total coloring with eight colors. In another preprint,
Wu and Peng~\cite[Theorem~1.1]{WP} presented a
computer-assisted proof of the eight-color bound for all
graphs of maximum degree at most six.

Using our packing theorem for six-regular graphs
(Theorem~\ref{thm:sixfourpack}), we give a computer-free proof
of the degree-six case of the Total Coloring Conjecture
and thereby obtain the following theorem.

\Needspace{4\baselineskip}
\begin{theorem}\label{thm:sixtotaleight}
Every finite simple graph $G$ with $\Delta(G)\le6$ satisfies $\chi''(G)\le\Delta(G)+2$.
\end{theorem}

For six-regular graphs, the marked decomposition of Wu and
Peng~\cite[Proposition~2.1]{WP} already implies the existence
of a maximal packing of four matchings. In their
decomposition, each vertex is covered by at least three of
the four matchings, and the missing matching colors of the
vertices covered by exactly three matchings form a proper
coloring of the subgraph induced by these vertices. The
former property ensures that the sets of unmatched vertices
are pairwise disjoint, and the latter ensures that each
matching is maximal.

In Theorem~\ref{thm:sixfourpack}, we strengthen this conclusion by
showing that the four maximal matchings can be chosen to
maximize their total size among \emph{all} admissible packings
of four matchings, even when the matchings are not required
to be maximal. This optimality property enables us to rule
out conflicts using alternating paths.

Each of the four matchings is assigned a distinct color,
which is also assigned to all vertices left unmatched by
that matching. The uncolored edges then form a spanning
subgraph in which every vertex has degree two or three.
To complete the total coloring with four additional colors,
we adapt the method of Wu and Peng~\cite[Sections~3--5]{WP},
in which vertices request neighbors of prescribed colors
and directed cycles arise from dependencies among recoloring
operations.
Our computer-free proof relies on three refinements
of this method. First, we establish a clique extension
lemma for cliques of arbitrary order at least three,
which implies that every vertex-minimal counterexample
$G$ to the Total Coloring Conjecture satisfies
$\omega(G)\le\Delta(G)-1$.
Second, by reserving neighbors before exchanging
vertices in cliques, we can treat three-vertex paths
alongside isolated vertices and pairs of adjacent
vertices. Finally, we give a direct combinatorial proof of the
asymmetric request rule and adapt the fixed-point
argument of Wu and Peng~\cite[Section~5]{WP} to
directed cycles involving pairs of adjacent vertices
and three-vertex paths.

\subsection{Organization}

Our proof of the packing theorems draws on independent
transversals and hypergraph matching~\cite{Hax,AH,HaxL}.
In Section~\ref{sec:indeptransvls}, we establish a weighted criterion 
for choosing either a vertex or a label for each part of
a vertex partition so that the chosen vertices form an
independent set and the chosen labels are pairwise distinct.
Section~\ref{sec:packmaxmatch} applies this criterion to replace
one matching at a time while preserving admissibility and
maximum total size. Section~\ref{sec:fourmaxmatdsix} refines the
replacement procedure for six-regular graphs.

Section~\ref{sec:transfercolor} develops a recoloring
procedure for executing a prescribed schedule of color
transfers and establishes the local color relations
needed to resolve cyclic dependencies.
In Section~\ref{sec:totalcolordegsix}, we construct a suitable schedule and show that every directed cycle selected for a batch can be closed, completing the proof of Theorem~\ref{thm:sixtotaleight}. The final section discusses
a limitation of the packing approach in higher degrees.

\section{A weighted criterion for independent transversals}\label{sec:indeptransvls}

Given a partition of the vertex set of a graph, an
\emph{independent transversal} is an independent set
containing exactly one vertex from each part. We consider
a more general setting in which each part is assigned a
list of labels and may be represented by either a vertex
from that part or a label from its list. The chosen vertices
must form an independent set, and the chosen labels must
be pairwise distinct, although the lists may overlap.

We incorporate vertex and label weights into Meshulam's
deletion and explosion method~\cite{Meshulam} and use
ideas from the homological version of Hall's
theorem~\cite[Proposition~5.1]{ABM}. The proof is
self-contained and uses simplicial chains. A key feature
of our criterion is that individual parts may have weight
less than one, provided that the total weight deficit is
strictly less than one. This flexibility is essential to
the proof of Proposition~\ref{prop:rmodtri}.

\Needspace{4\baselineskip}
\begin{lemma}\label{lem:weightindeprep}
Let $V(F)$ be partitioned into sets $V_C$ indexed by a finite set $\boldsymbol{\mathcal C}$, allowing empty
parts. Each $C$ also has a finite set $L_C$ of labels. Assign nonnegative weights $\rho(x)$ to
vertices and $\lambda(C,t)$ to occurrences $t\in L_C$. Let
\[
 a_C=\sum_{x\in V_C}\rho(x)+\sum_{t\in L_C}\lambda(C,t),
 \qquad \rho(U)=\sum_{x\in U}\rho(x).
\]

Suppose that

\begin{enumerate}
\item $\sum_{C:t\in L_C}\lambda(C,t)\le1$ for every label $t$, and
$\sum_{C\in\boldsymbol{\mathcal C}}(1-a_C)_+<1$, where $z_+=\max\{z,0\}$.
\item Every nonempty subgraph $F'$ of $F$ without isolated vertices contains an edge $uv$ with
$\rho(N_{F'}[u]\cup N_{F'}[v])\le1$. Here $N_{F'}[u]$ is the closed neighborhood of $u$, and
the subgraph need not be induced.
\end{enumerate}

Then each $C$ can be represented by a vertex of $V_C$ or a label in $L_C$ so that the chosen
vertices are independent in $F$ and the chosen labels are distinct.
\end{lemma}
\begin{proof}

If $\boldsymbol{\mathcal C}=\varnothing$, the empty choice
suffices. Otherwise, for each label $t$, let
\( B_t=\{(C,t):C\in\boldsymbol{\mathcal C},\ t\in L_C\}\).
We construct an auxiliary graph $Z$ as the disjoint union of $F$ and the complete graphs on the sets $B_t$. More
precisely,
\[
 V(Z)=V(F)\sqcup\bigsqcup_t B_t,
 \qquad
 E(Z)=E(F)\sqcup\bigsqcup_t \binom{B_t}{2},
\]
where $\sqcup$ and $\bigsqcup$ denote disjoint unions and
$\binom{B_t}{2}$ denotes the family of all two-element
subsets of $B_t$.
The sets
\[
 Z_C=V_C\sqcup\{(C,t):t\in L_C\},
 \qquad C\in\boldsymbol{\mathcal C},
\]
form a partition of $V(Z)$. An independent transversal
of this partition yields the desired representatives,
since the selected vertices of $F$ form an independent
set and each clique $B_t$ contains at most one selected
vertex.

\stephead{A lower bound on the number of explosions.}
Fix a nonempty subfamily $I\subseteq\boldsymbol{\mathcal C}$.
We construct a rooted tree with root
\( Z_I=Z\left[\bigcup_{C\in I}Z_C\right]\)
and show that every branch ending in the empty graph
contains at least $|I|$ explosions.
A node $Y$ is a leaf if $Y$ is empty or contains an isolated
vertex. Otherwise, let $F'$ be the subgraph of $Y$ obtained
by deleting all label vertices. Since no vertex of $F$ is
adjacent to a label vertex, $F'$ is a subgraph of $F$ without
isolated vertices. If $F'$ is nonempty, choose an edge $uv$
of $F'$ satisfying condition~(2). Otherwise, choose an
arbitrary edge $uv$ of $Y$. In either case, the two children
of $Y$ and the corresponding costs are
\[
 Y-uv \quad\text{at cost }0,\qquad
 Y-(N_Y[u]\cup N_Y[v])\quad\text{at cost }1.
\]
The first operation deletes only the edge $uv$, whereas
the second, called an \emph{explosion}, deletes both endpoints
of $uv$ together with all their neighbors. The tree is finite
because each operation strictly decreases the number of edges.

Consider any branch ending in the empty graph. Since edge
deletions remove no vertices, every vertex of $Z_I$ must
be removed by an explosion along this branch. By
condition~(2), each explosion at an edge of $F$ removes
vertices of $F$ of total weight at most one and no label
vertices. Similarly, an explosion at an edge within $B_t$
removes only vertices corresponding to the label $t$,
since neither operation adds edges. Thus, each distinct
label occurring in $Z_I$ requires at least one separate
explosion, even if earlier edge deletions have disconnected
the corresponding label class.

Let $m$ denote the number of explosions along this branch.
By the preceding observations and condition~(1),
\[
\begin{aligned}
 m\ge \sum_{C\in I}\rho(V_C)
      +\left|\bigcup_{C\in I}L_C\right|
 \ge \sum_{C\in I}a_C
 \ge |I|-\sum_{C\in I}(1-a_C)_+>|I|-1.
\end{aligned}
\]
Since $m$ is an integer, it follows that $m\ge |I|$.

\stephead{Filling cycles.}
The independence complex $K(Y)$ of a graph $Y$ consists of all independent sets of $Y$, including the empty set. We work with augmented simplicial chains over $\mathbb F_2$. For $j\ge -1$, the chain group $C_j(K(Y))$ is the vector
space with basis consisting of all faces of cardinality $j+1$, and $C_j(K(Y))=0$ for $j<-1$. In particular, the empty face $\varnothing$ is a basis element of $C_{-1}(K(Y))$ and is distinct from the zero chain.

The boundary operator $\partial$ is defined on basis faces by
\[
 \partial\sigma
 =\sum_{v\in\sigma}(\sigma\setminus\{v\})
\]
and extended linearly. In particular,
$\partial\{v\}=\varnothing$ and $\partial\varnothing=0$.
Since any two distinct vertices can be deleted in either
order, each term in $\partial^2\sigma$ occurs twice and
hence vanishes over $\mathbb F_2$. Thus $\partial^2=0$.
A \emph{$j$-cycle} is a chain $z\in C_j(K(Y))$ satisfying
$\partial z=0$, and a \emph{filling} of $z$ is a chain
$c\in C_{j+1}(K(Y))$ satisfying $\partial c=z$.

We prove the following assertion simultaneously for all
integers $b$.

\medskip
\noindent
\emph{If every branch from $Y$ to the empty graph has
cost at least $b$, then every $j$-cycle in $K(Y)$ with
$-1\le j\le b-2$ has a filling in $K(Y)$.}
\medskip

If no such branch exists, the hypothesis holds for every
integer $b$, and the assertion guarantees fillings in all
dimensions. The proof proceeds by induction on the height of the subtree rooted at $Y$, defined as the number of edges in a longest path from $Y$ to a leaf.

\medskip
\noindent
\emph{Base case.}
Suppose that $Y$ has height zero. If $Y$ is the empty
graph, the trivial branch has cost zero, so $b\le0$ and
there is no integer $j$ satisfying $-1\le j\le b-2$. Otherwise, $Y$ contains an isolated vertex $x$. Since
adjoining $x$ to any independent set not containing it
preserves independence, the linear map
\( s\colon C_j(K(Y))\longrightarrow C_{j+1}(K(Y))
\)
is well defined on basis faces by
\[
 s(\sigma)=
 \begin{cases}
   \sigma\cup\{x\}, & \text{if }x\notin\sigma,\\
   0,               & \text{if }x\in\sigma.
 \end{cases}
\]
For $j<-1$, let $s$ be the zero map.

If $x\notin\sigma$, deleting $x$ from $\sigma\cup\{x\}$
recovers $\sigma$, whereas deleting any other vertex
contributes to $s\partial\sigma$. Hence, 
\( \partial s(\sigma)=\sigma+s\partial(\sigma).
\)
This identity also holds for $\sigma=\varnothing$.
If $x\in\sigma$, then $s(\sigma)=0$, and deleting $x$
is the only term in $\partial\sigma$ that yields a
nonzero image under $s$. Consequently, \(
 s\partial(\sigma)=\sigma\).
In both cases, 
\( \partial s+s\partial=\operatorname{id}\).
It follows that every cycle $z$ satisfies
\(\partial(sz)=z+s(\partial z)=z\), so $sz$ is a filling of $z$.

\medskip
\noindent
\emph{Inductive step.}
Suppose that $Y$ has positive height and that the assertion
holds for all smaller heights and all integers $b$.
Let $z$ be a $j$-cycle in $K(Y)$ with $-1\le j\le b-2$.
Since the edge leading to the deletion child $Y-uv$ has
cost zero, every branch from $Y-uv$ to the empty graph
has cost at least $b$. Moreover,
\( K(Y)\subseteq K(Y-uv)\).
The induction hypothesis therefore yields a chain
$c\in C_{j+1}(K(Y-uv))$ such that $\partial c=z$.

Every face of $K(Y-uv)$ that does not belong to $K(Y)$
contains both $u$ and $v$. If $j=-1$, then $c$ is a
$0$-chain and hence already belongs to $C_0(K(Y))$.
It is therefore a filling of $z$ in $K(Y)$.

Suppose now that $j\ge0$, and let
\( Y'=Y-(N_Y[u]\cup N_Y[v])\).
Removing $u$ and $v$ from any face of
$K(Y-uv)\setminus K(Y)$ leaves an independent set in
$Y'$, since none of the remaining vertices is adjacent
to either $u$ or $v$. Thus $c$ admits a unique decomposition
\[
 c=c_0+\{u,v\}*a,
 \qquad
 c_0\in C_{j+1}(K(Y)),\quad
 a\in C_{j-1}(K(Y')).
\]
Here $*$ denotes the operation of adjoining the indicated
vertices to each basis face and extending linearly.
Taking boundaries gives
\[
 z=\partial c
  =\partial c_0+\{u\}*a+\{v\}*a
   +\{u,v\}*\partial a.
\]
Only the last term can contain faces involving both $u$
and $v$. Since $z\in C_j(K(Y))$, no such face occurs
in $z$. Hence, 
\( \{u,v\}*\partial a=0\).
As the map $\sigma\mapsto\{u,v\}\cup\sigma$ is injective
on the faces of $K(Y')$, it follows that $\partial a=0$.
For $j=0$, this also follows directly from
$a\in C_{-1}(K(Y'))$ and $\partial\varnothing=0$.

Since the edge leading to the explosion child $Y'$ has
cost one, every branch from $Y'$ to the empty graph has
cost at least $b-1$. As
\( -1\le j-1\le (b-1)-2\), 
the induction hypothesis yields a chain
$a'\in C_j(K(Y'))$ such that $\partial a'=a$.
Consequently,
\[
 \partial(\{u,v\}*a')
 =\{u\}*a'+\{v\}*a'+\{u,v\}*a.
\]
Over $\mathbb F_2$, the two occurrences of $\{u,v\}*a$
cancel, giving
\[
 c'=c+\partial(\{u,v\}*a')=c_0+\{u\}*a'+\{v\}*a'.
\]
Since every vertex of $Y'$ is nonadjacent to both $u$
and $v$, the chain $c'$ belongs to $C_{j+1}(K(Y))$.
Furthermore,
\[
 \partial c'
 =\partial c+\partial^2(\{u,v\}*a')
 =\partial c=z.
\]
Thus $c'$ is a filling of $z$ in $K(Y)$, completing
the induction.

\stephead{Recovering the representatives.}
Let $\Sigma$ be the simplex on $\boldsymbol{\mathcal C}$.
We construct a chain map
\( T\colon C_*(\Sigma)\longrightarrow C_*(K(Z))\)
by induction on $|I|$ such that, for every
$I\subseteq\boldsymbol{\mathcal C}$,
\[
 T(I)\in C_{|I|-1}(K(Z_I)),\qquad
 \partial T(I)=T(\partial I).
\]
We use the same notation for \(I=\varnothing\), in which case \(Z_I\) is the empty graph. Set $T(\varnothing)=\varnothing$. Suppose that both
conditions hold for all proper faces of a nonempty face
$I$ of $\Sigma$. Since the images of these faces are
supported in $K(Z_I)$ and
\( \partial T(\partial I)=T(\partial^2 I)=0\),
the chain $T(\partial I)$ is a cycle of dimension $|I|-2$
in $K(Z_I)$. In particular, this dimension is $-1$ when
$|I|=1$. By the preceding assertion applied at the root
$Z_I$ with $b=|I|$, this cycle has a filling in $K(Z_I)$.
Taking such a filling as $T(I)$ completes the inductive
construction.

The projection that maps each vertex of $Z$ to the index
of its part induces a linear map
\( P\colon C_*(K(Z))\longrightarrow C_*(\Sigma)\).
More precisely, if the vertices of a face $\sigma$ belong
to pairwise distinct parts, then $P(\sigma)$ is the face
of $\Sigma$ consisting of the corresponding indices.
Otherwise, $P(\sigma)=0$. In particular,
$P(\varnothing)=\varnothing$. The map $P$ commutes with the boundary operator, that is,
\( \partial P=P\partial\).
This identity is immediate when the vertices of $\sigma$
belong to pairwise distinct parts. Otherwise, every term
of $\partial\sigma$ has zero image under $P$ unless exactly
one part contains two vertices of $\sigma$ and every other
part meets $\sigma$ in at most one vertex. In this case,
deleting either of the two vertices in the repeated part
yields the same image under $P$, and the two contributions
cancel over $\mathbb F_2$.

Finally, we prove by induction on $|I|$ that
\(PT(I)=I\) for every \(I\subseteq\boldsymbol{\mathcal C}\).
The identity holds for $I=\varnothing$, since both maps
fix the empty face. Suppose that $I\ne\varnothing$ and
that the identity holds for all proper faces of $I$.
Since both $P$ and $T$ commute with the boundary operator,
\( \partial PT(I)=PT(\partial I)=\partial I\ne0\). 
This also holds when $|I|=1$, since the boundary of a
singleton is the empty face, which is distinct from the
zero chain.

By construction, $T(I)$ is supported in $K(Z_I)$.
Consequently, $PT(I)$ is a chain of dimension $|I|-1$
supported on the simplex on $I$. The only face of this
dimension in that simplex is $I$ itself. Since
$\partial PT(I)\ne0$, the coefficient of $I$ must be
one, and hence $PT(I)=I$. In particular,
\( PT(\boldsymbol{\mathcal C})=\boldsymbol{\mathcal C}\). 
Thus, at least one face in the support of
$T(\boldsymbol{\mathcal C})$ meets each part $Z_C$
in exactly one vertex. Since this face is an independent
set in $Z$, it is an independent transversal of the
partition and yields the desired representatives.
\end{proof}

\section{Packing maximal matchings in regular graphs}
\label{sec:packmaxmatch}

For fixed $p$, an admissible packing of $p$ matchings is \emph{optimal} if its total size is maximum among all admissible packings of $p$ matchings. We begin with an optimal packing and replace one matching at a time while preserving admissibility and optimality. 
It is essential to distinguish between maximality in $G$ and maximality in the subgraph obtained by deleting the edges of the other matchings. Two vertices left unmatched by one matching may be joined by an edge belonging to another matching, in which case the former matching is not maximal in $G$.

\subsection{The initial packing}\label{subsec:initialpack}

\stephead{A decomposition from the Tutte--Berge formula.}
For a graph $J$, let $o(J)$ denote the number of components
of odd order in $J$. By the Tutte--Berge formula~\cite{Tutte,Berge},
the number of vertices left unmatched by a maximum matching
of $J$ is
\(    \max_{S\subseteq V(J)}\bigl(o(J-S)-|S|\bigr)\). 
Among all sets attaining this maximum, we choose a set $S$
of largest cardinality. Every component of $J-S$ has odd
order. Otherwise, adding any vertex of a component of even
order to $S$ would increase the number of odd components
by at least one, yielding a larger set attaining the same
maximum.

Moreover, every component $C$ of $J-S$ is
\emph{factor-critical}, that is, $C-v$ has a perfect
matching for every $v\in V(C)$. Suppose to the contrary
that $C-v$ has no perfect matching for some $v\in V(C)$.
Since $C-v$ has even order, every maximum matching of
$C-v$ leaves at least two vertices unmatched. The
Tutte--Berge formula therefore yields a set
$Z\subseteq V(C)\setminus\{v\}$ such that
$o(C-v-Z)\ge |Z|+2$. Let $S'=S\cup Z\cup\{v\}$. Then
\[
\begin{aligned}
 o(J-S')-|S'|=o(J-S)-1+o(C-v-Z)-|S|-|Z|-1 \ge o(J-S)-|S|.
\end{aligned}
\]
Thus $S'$ also attains the maximum, contradicting the
choice of $S$ since $|S'|>|S|$.

We identify components with their vertex sets when taking
intersections or counting vertices. Let
$\boldsymbol{\mathcal C}$ be the set of components of $J-S$.
The \emph{incidence graph} is the bipartite graph with
partite sets $S$ and $\boldsymbol{\mathcal C}$, in which
$y\in S$ is adjacent to $C\in\boldsymbol{\mathcal C}$ if
and only if $y$ has a neighbor in $C$.

For any matching of $J$, at most $|S|$ components of
$J-S$ are joined to $S$ by matching edges. Each of the
other components has odd order and therefore contains at
least one unmatched vertex. Equality in the Tutte--Berge
formula implies that every maximum matching of $J$ pairs
the vertices of $S$ with distinct components of $J-S$,
covers every vertex of each paired component, and leaves
exactly one vertex unmatched in each unpaired component.

Conversely, any matching of the incidence graph saturating
$S$ gives rise to a maximum matching of $J$. For each
matched pair $yC$, choose an edge $yv$ of $J$ with
$v\in C$ and a perfect matching of $C-v$. In each unpaired
component $C$, choose an arbitrary vertex $v\in C$ to
leave unmatched and take a perfect matching of $C-v$.
Such perfect matchings exist by factor-criticality.
The resulting matching leaves exactly $o(J-S)-|S|$
vertices unmatched and is therefore maximum by the
Tutte--Berge formula. In particular, the unique unmatched
vertex in each unpaired component can be prescribed
arbitrarily.

\stephead{Augmenting an incidence matching.}
To ensure that all previously paired components remain
paired, we use the following consequence of the augmenting
path criterion~\cite{BergeAug}. Let $H$ be a bipartite graph
with partite sets $S$ and $\boldsymbol{\mathcal D}$, and let
$P$ be a matching saturating $S$. Let $Q$ be any matching
of $H$. If $Q$ does not saturate $S$, choose a vertex
$y\in S$ left unmatched by $Q$.
The component of the symmetric difference
$P\mathbin{\triangle}Q$ containing $y$ is an alternating
path starting with an edge of $P$. This path cannot end
with an edge of $Q$, since its other endpoint would then
belong to $S$ and be unmatched by $P$, contrary to the
choice of $P$. Hence the path ends at a vertex of
$\boldsymbol{\mathcal D}$ left unmatched by $Q$ and is
therefore a $Q$-augmenting path.
Replacing the edges of $Q$ along this path by those of
$P$ increases the size of $Q$ by one while preserving
the coverage of every previously matched vertex.
Repeating this operation yields a matching saturating $S$
that covers every vertex originally covered by $Q$.
In particular, when applied to the incidence graph,
this procedure preserves all previously paired components,
although their partners in $S$ may change.

\stephead{Alternating paths in an optimal packing.}
Let $(M_1,\ldots,M_j)$ be an optimal admissible packing
of a graph $G$. For $1\le i\le j$, let $D_i=D(M_i)$,
and let
\(  L=G-\bigcup_{i=1}^{j}M_i \)
be the spanning subgraph consisting of the unused edges.
We regard each $M_i$ as the set of edges of color $i$.

\Needspace{4\baselineskip}
\begin{lemma}\label{lem:dineighbor}
For every $x\in D_i$, the vertex $x$ has no neighbor
in $D_i$ and at most one neighbor in each $D_h$ with
$h\ne i$ in the graph $L$. Moreover, any such neighbor
in $D_h$ is the other endpoint of the alternating path
in $M_i\cup M_h$ starting at $x$.
\end{lemma}

\begin{proof}
Any edge of $L$ with both endpoints in $D_i$ could be
added to $M_i$, contradicting optimality.

Suppose that $xy\in E(L)$, where $x\in D_i$ and
$y\in D_h$ with $h\ne i$. By admissibility, $x$ is
covered by $M_h$ and $y$ by $M_i$. Thus both vertices
have degree one in $M_i\cup M_h$. If they belong to
distinct components of $M_i\cup M_h$, interchange
colors $i$ and $h$ along the alternating path containing
$x$. This interchange preserves the total size of the
packing and the number of matchings covering each vertex,
and hence preserves admissibility. Both $x$ and $y$ are
now unmatched by $M_h$, so adding $xy$ to $M_h$ increases
the total size by one, contradicting optimality.

Consequently, $y$ is the other endpoint of the alternating
path starting at $x$. Since this endpoint is unique,
$x$ has at most one neighbor in $D_h$ in $L$.
\end{proof}

\Needspace{4\baselineskip}
\begin{lemma}\label{lem:padmisspack}
Every $r$-regular graph with $r\ge1$ admits an admissible
packing of $p$ matchings for every integer $p$ satisfying
$1\le p\le r+1$.
\end{lemma}
\begin{proof}
By Vizing's edge-coloring theorem~\cite{Vizing64}, every
$r$-regular graph $G$ admits a proper edge coloring with
colors from $\{1,\ldots,r+1\}$. For each $i$, let $M_i$
be the set of edges of color $i$. The matchings
$M_1,\ldots,M_{r+1}$ are pairwise edge-disjoint.
Since the $r$ edges incident with each vertex have
distinct colors, every vertex is left unmatched by
exactly one of these matchings. Thus
$(M_1,\ldots,M_{r+1})$ is an admissible packing, and
any $p$ of its members form an admissible packing
of $p$ matchings. The bound $r+1$ is best possible, since every vertex
is covered by at least $p-1$ matchings in an admissible
packing of $p$ matchings.
\end{proof}

For each $p$ in this range,
the existence of an optimal admissible packing follows
from the finiteness of $G$. We now investigate for
which values of $p$ each matching can be made maximal
in $G$ while preserving both admissibility and
optimality.

\subsection{Replacing a matching}\label{subsec:replacematch}

\stephead{Basic properties of the remaining graph.}
Let $G$ be an $r$-regular graph, and let
$(M_1,\ldots,M_p)$ be an optimal admissible packing of
$p=k+1$ matchings. We designate $M_p$ as the matching
to be replaced and keep $M_1,\ldots,M_k$ fixed. Let
\[
    W=\bigcup_{i=1}^{k}D_i,\qquad
    J=G-\bigcup_{i=1}^{k}M_i,\qquad
    q=r+1-k.
\]

In Sections~\ref{sec:packmaxmatch} and~\ref{sec:fourmaxmatdsix}, a vertex is called
\emph{ordinary} if it lies outside $W$. In particular,
every vertex of $D_p$ is ordinary.
Each ordinary vertex is covered by all of the first $k$
matchings, whereas each vertex of $W$ is covered by exactly
$k-1$ of them. 
The graph $J$ satisfies the following properties:
\begin{equation}\label{eq:jgraph3.1}
    d_J(v)=q-1+\mathbf{1}_{v\in W},\qquad
    \Delta(J[W])\le k,\qquad
    \omega(J[W])\le k\quad (k\ge2).
\end{equation}

The degree formula follows directly from the preceding
observation. To verify the other two bounds, recall that
$W$ is the disjoint union of $D_1,\ldots,D_k$ and that
$L=J-M_p$. By Lemma~\ref{lem:dineighbor}, each vertex of $D_i$
has no neighbor in $D_i$ and at most one neighbor in each
of the other $k-1$ classes in $L$. Consequently,
$\Delta(L[W])\le k-1$. Adding the edges of $M_p$ back
to $L$ increases the degree of each vertex by at most
one, giving $\Delta(J[W])\le k$.

Suppose that $k\ge2$ and that $J[W]$ contains a clique
$K$ of order $k+1$. Since $\Delta(L[W])\le k-1$, each
vertex of $K$ must be matched by $M_p$ to another vertex
of $K$. Thus the edges of $M_p$ contained in $K$ form
a perfect matching of $K$. The existence of such a perfect matching implies that
$k+1$ is even and hence at least four.

After deleting these edges,
any two vertices of $K$ are either adjacent in $L$ or
have a common neighbor in $K$ in the graph $L$. By
Lemma~\ref{lem:dineighbor}, adjacent vertices cannot belong to
the same class $D_i$, nor can two vertices with a common
neighbor in $K$. The $k+1$ vertices of $K$ must therefore
belong to distinct classes, contradicting the fact that
there are only $k$ such classes. This proves
$\omega(J[W])\le k$.

By admissibility, $M_p$ covers every vertex of $W$.
If $M_p$ were not a maximum matching of $J$, an
$M_p$-augmenting path~\cite{BergeAug} would yield a
larger matching of $J$ covering every vertex of $W$,
contradicting the optimality of the packing. A maximum
matching of $J$ covering $W$ is called a
\emph{replacement} for $M_p$. Replacing $M_p$ by any
such matching preserves both admissibility and optimality.

\stephead{Reachable components and candidate vertices.}
Choose a set $S$ for $J$ as in Section~\ref{subsec:initialpack},
and let $P$ be the matching in the incidence graph
induced by $M_p$. To identify the components whose
pairing status can change, we direct every incidence
from a component of $J-S$ towards its neighbor in $S$
and add the reverse arc for each edge of $P$.

Let $\boldsymbol{\mathcal R}$ and $S_R$ denote,
respectively, the components of $J-S$ and the vertices
of $S$ reachable from the unpaired components in this
directed graph. Each vertex of $S_R$ is paired by $P$
with a component in $\boldsymbol{\mathcal R}$. Conversely,
each paired component in $\boldsymbol{\mathcal R}$ can
be reached only through its partner in $S_R$. Thus no
edge of $P$ has exactly one endpoint in
$\boldsymbol{\mathcal R}\cup S_R$.

Every component outside $\boldsymbol{\mathcal R}$ is
paired, and these pairs are kept fixed. The restriction
of $P$ to the subgraph induced by
$\boldsymbol{\mathcal R}\cup S_R$ saturates $S_R$.
The augmentation procedure of Section~\ref{subsec:initialpack}
therefore applies within this subgraph.

For each $C\in\boldsymbol{\mathcal R}$, the ordinary
vertices of $C$ are called its \emph{candidates}.
We claim that any candidate $x\in C$ can be left
unmatched by a replacement. Consider a shortest directed
path from an unpaired component to $C$. The edges of
this path alternate between edges outside $P$ and edges
of $P$, since traversing a matched incidence in both
directions would repeat a vertex. Taking the symmetric
difference of $P$ with the edge set of this path leaves
$C$ unpaired while preserving the saturation of $S$.
If $C$ is already unpaired, the path has length zero
and no change is needed.

Leave $x$ unmatched in $C$ and retain the original
unmatched vertex in every other unpaired component.
All these vertices lie outside $W$. By factor-criticality
and the decomposition in Section~\ref{subsec:initialpack}, this
choice yields a maximum matching of $J$ covering $W$,
as required.

\stephead{Conflicts between candidates.}
We construct a \emph{conflict graph} $F$ on the set of
all candidates. Two candidates in distinct components
are adjacent in $F$ if they are adjacent in $G$ and
some replacement leaves both unmatched. The preceding argument shows that each candidate can
be left unmatched by some replacement, but does not
guarantee that two candidates in distinct components 
can be left unmatched by the same replacement.
The definition of $F$ explicitly requires such a
replacement for each conflict edge. Since no edge
of $J-S$ joins distinct components, every edge of $F$
belongs to one of the matchings $M_1,\ldots,M_k$.

For each candidate $x$, let
\(    t(x)=|N_J(x)\cap W|\). 
Consider a replacement leaving $x$ unmatched. All edges
of $J$ joining $x$ to $W$ are unused in the resulting
optimal packing. By Lemma~\ref{lem:dineighbor}, their other
endpoints belong to distinct classes among
$D_1,\ldots,D_k$. In particular, $t(x)\le k$.

Each of these $t(x)$ classes excludes a possible conflict
of the corresponding color at $x$. To see this, suppose
that $x$ has a neighbor $z\in D_i$ in $J$ and that
$xy\in M_i$ is an edge of $F$. By the definition of $F$,
there exists a replacement $M'_p$ leaving both $x$ and
$y$ unmatched. The alternating path in $M_i\cup M'_p$
starting at $x$ consists of the single edge $xy$.
However, $xz$ is unused in the resulting packing, so
Lemma~\ref{lem:dineighbor} implies that $z$ is the other endpoint
of this path. This gives $y=z$, contradicting the fact
that $y$ is ordinary and $z\in W$.

Since at most one edge of each of the other $k-t(x)$
colors is incident with $x$, it follows that
\begin{equation}\label{eq:tx3.2}
    t(x)\le k,\qquad d_F(x)\le k-t(x).
\end{equation}

\stephead{From representatives to a replacement.}
To apply Lemma~\ref{lem:weightindeprep}, we take
$\boldsymbol{\mathcal C}=\boldsymbol{\mathcal R}$ and,
for each $C\in\boldsymbol{\mathcal R}$, set
\[
    V_C=C\setminus W,\qquad
    L_C=\{y\in S:N_J(y)\cap C\ne\varnothing\}.
\]
Every label in $L_C$ belongs to $S_R$ by the definition
of reachability. For each $y\in L_C$, assign the weight
\begin{equation}\label{eq:labelweight3.3}
    \lambda(C,y)=\frac{e_J(y,C)}{d_J(y)},
\end{equation}
where $e_J(y,C)$ denotes the number of edges of $J$
joining $y$ to vertices of $C$. Since the components
of $J-S$ are pairwise disjoint,
\[
    \sum_{C:y\in L_C}\lambda(C,y)
    =\frac{\sum_{C:y\in L_C}e_J(y,C)}{d_J(y)}
    \le1.
\]
It remains to choose suitable vertex weights.

Once the hypotheses of Lemma~\ref{lem:weightindeprep} are satisfied,
the lemma yields a representative for each component
in $\boldsymbol{\mathcal R}$. The selected labels are
pairwise distinct and therefore define a partial matching
in the incidence graph. By the augmentation procedure
described above, this matching can be augmented within
the subgraph induced by $\boldsymbol{\mathcal R}\cup S_R$
to saturate $S_R$ while keeping every component represented
by a label paired. Together with the fixed pairs outside
this subgraph, the augmented matching saturates $S$.

Every unpaired component is therefore represented by a
candidate. Leaving the selected candidate unmatched in
each such component and using factor-criticality to
complete the matching yields a maximum matching of $J$
covering $W$, and hence a replacement for $M_p$.

The vertices left unmatched by this replacement are
ordinary and belong to distinct components of $J-S$.
If two of them were adjacent in $G$, the replacement
itself would witness their adjacency in $F$, contradicting
the independence of the selected candidates guaranteed
by Lemma~\ref{lem:weightindeprep}. The unmatched vertices therefore
form an independent set in $G$, so the replacement is
maximal in $G$.

\subsection{The general weight bound}\label{subsec:genewegboud}

\begin{proof}[Proof of Theorem~\ref{thm:pmaxpack}]
Let $k=\lfloor(r+1)/(3-1/s)\rfloor$. Then
\[
    2\le k\le\frac{2(r+1)}5<r,
    \qquad
    q=r+1-k\ge(2-1/s)k\ge3k/2.
\]
By Lemma~\ref{lem:padmisspack}, $G$ admits an admissible packing
of $k+1$ matchings. We begin with an optimal such packing
and follow the replacement procedure described in
Section~\ref{subsec:replacematch}.

\stephead{Vertex weights and the explosion condition.}
For each candidate $x$, assign the weight
\[
    \rho(x)=\frac{1}{2k-t(x)}.
\]
Each neighbor of $x$ in $W$ in the graph $J$ excludes
a distinct possible conflict color at $x$, allowing a
larger weight to be assigned to $x$.
Let $F'$ be a nonempty subgraph of $F$ without isolated vertices, and let $\delta=\delta(F')\ge1$. Choose a
vertex $u$ of degree $\delta$ in $F'$ and any neighbor
$v$ of $u$ in $F'$. Since $\{u,v\}\subseteq N_{F'}[u]\cap N_{F'}[v]$,
\[
\begin{aligned}
 |N_{F'}[u]\cup N_{F'}[v]|
 \le (\delta+1)+(d_{F'}(v)+1)-2\le \delta+k.
\end{aligned}
\]
By~\eqref{eq:tx3.2}, every $x\in V(F')$ satisfies
\(    t(x)\le k-d_F(x)
    \le k-d_{F'}(x)\le k-\delta\). 
So, $\rho(x)\le1/(k+\delta)$ for every
$x\in V(F')$, and
\(
    \rho\bigl(N_{F'}[u]\cup N_{F'}[v]\bigr)
    \le\frac{k+\delta}{k+\delta}=1.
\)
This verifies condition~(2) of Lemma~\ref{lem:weightindeprep}.

\stephead{The total weight of a component.}
Fix a component $C\in\boldsymbol{\mathcal R}$ and let
\[
    n=|C|,\quad w=|C\cap W|,\quad \ell=n-w, \quad
    e=e_J(C,S),\quad
    T=\sum_{x\in C\setminus W}t(x).
\]
Here $e_J(C,S)$ denotes the number of edges of $J$
joining $C$ to $S$. By~\eqref{eq:jgraph3.1} and~\eqref{eq:labelweight3.3},
the total weight of the labels available to $C$ satisfies
\[
    \sum_{y\in L_C}\lambda(C,y)
    =\sum_{y\in L_C}\frac{e_J(y,C)}{d_J(y)}
    \ge\frac{e}{q}.
\]
Our aim is to show that $a_C\ge1$ for every
$C\in\boldsymbol{\mathcal R}$. If $e\ge q$, the label weights alone give $a_C\ge1$.
If $t(x)=k$ for some candidate $x\in C$, then
$d_F(x)=0$ by~\eqref{eq:tx3.2}. In this case, increase
$\rho(x)$ to $1$. This adjustment does not affect
condition~(2) of Lemma~\ref{lem:weightindeprep}, since no subgraph
of $F$ without isolated vertices contains $x$.
Assume that 
 \[
    e<q,\qquad
    t(x)\le k-1\quad\text{for every }x\in C\setminus W.
\]

\stephead{Small components.}
Suppose first that $n=1$, say $C=\{x\}$. If $x\in W$,
then $e=d_J(x)=q$, contrary to $e<q$. Thus $x$ is
ordinary and $d_J(x)=q-1$. Let $t=t(x)$. Since all
neighbors of $x$ in $J$ belong to $S$, the total label
weight of $C$ is
\(
    \frac{q-1-t}{q-1}+\frac{t}{q}
    =1-\frac{t}{q(q-1)}.
\)
The inequalities $q\ge3k/2$ and $k\ge2$ give
\(
    t(2k-t)\le k^2\le q(q-1).
\)
Therefore,
\(
    \rho(x)=\frac{1}{2k-t}
    \ge\frac{t}{q(q-1)},
\)
and hence $a_C\ge1$. 
Every remaining component has odd order $n\ge3$.
Summing the degrees in $J$ over the vertices of $C$
gives
\(
    qn-\ell=2|E(J[C])|+e.
\)
Since $J$ is simple,
\(
    e\ge qn-\ell-n(n-1)=q-\ell+(n-1)(q-n).
\)
If $q\ge2k$ and $n\le q$, then
\(    a_C\ge\frac{e}{q}+\frac{\ell}{2k}
    \ge\frac{e+\ell}{q}\ge1\). The case $q\ge2k$ and $n>q$ will be treated below
together with the other large components. Suppose now that $q<2k$, and set
\(    \alpha=\frac{q-k}{k}.\)
Then $1-1/s\le\alpha<1$. Since $J$ is a subgraph of
$G$, every subgraph $H$ of $J$ is $K_{s+1}$-free.
Let $m=|V(H)|$. By Tur\'an's theorem~\cite{Turan},
the number of edges of $H$ is at most that of the
balanced complete $s$-partite graph on $m$ vertices.
If its part sizes are $m_1,\ldots,m_s$, allowing empty
parts, then
\[
    2|E(H)|
    \le m^2-\sum_{i=1}^{s}m_i^2
    \le (1-1/s)m^2
    \le\alpha m^2,
\]
where the second inequality follows from the
Cauchy--Schwarz inequality. Applying this bound to
$J[C]$ yields
\begin{equation}\label{eq:eqnlalpha3.4}
    e\ge qn-\ell-\alpha n^2.
\end{equation}

Since $r\ge6$ and $3k/2\le q<2k$, we have $k\ge3$
and $q\ge5$. For $3\le n\le q-2$, simplicity and
$\ell\le n$ give
\(    e\ge n(q-n)\ge2(q-2)\ge q,
\)
where the second inequality follows from
\(
    n(q-n)-2(q-2)=(n-2)(q-2-n)\ge0.
\)
For $n=q-1$, inequality~\eqref{eq:eqnlalpha3.4} gives
\(
    e\ge(q-1)^2(1-\alpha)
    \ge\frac{(q-1)^2}{k}\ge q.
\)
The second inequality follows from
$(1-\alpha)k=2k-q\ge1$. For the last inequality,
if $q\ge6$, then $k\le2q/3$ and
\(
    (q-1)^2\ge\frac{2q^2}{3}\ge kq.
\)
If $q=5$, then $k=3$ and $(q-1)^2=16>15=kq$.
Both cases contradict $e<q$.

\stephead{Large components.}
It remains to consider $n>q$ when $q\ge2k$ and
$n\ge q$ when $q<2k$. The following estimates apply
to both cases, using only the assumption $n\ge q$.
By~\eqref{eq:jgraph3.1}, each vertex of $C\cap W$ has at
least $q-k$ ordinary neighbors in $J$. At most $e$ of the corresponding edges leave $C$, and each of the remaining edges contributes one to $T$. Since
$w=n-\ell\ge q-\ell$, we have 
\(
    (k-1)\ell\ge T
    \ge w(q-k)-e
    \ge(q-\ell)(q-k)-e.
\)
Rearranging gives
\((q-1)\ell\ge q(q-k)-e\). 
Using $e\le q-1$, we obtain
\(    \ell\ge q-k-\frac{k-1}{q-1}>q-k-1\). 
Since $\ell$ is an integer,
\(    \ell\ge q-k.\)
Let
\(
    B=\sum_{x\in C\setminus W}(2k-t(x))
    =2k\ell-T.
\)
Each summand is at least $k+1$, and
\(    (k+1)(q-k)-q=k(q-k-1)\ge0.\)
The Cauchy--Schwarz inequality gives
\[
    \left(\sum_{x\in C\setminus W}(2k-t(x))\right)
    \left(\sum_{x\in C\setminus W}
    \frac{1}{2k-t(x)}\right)\ge\ell^2.
\]
Consequently,
\begin{equation}\label{eq:bigbrhoweight3.5}
    B\ge(k+1)\ell\ge q,\qquad
    \sum_{x\in C\setminus W}\rho(x)
    \ge\frac{\ell^2}{B}.
\end{equation}

For $q\ge2k$, set $\alpha=1$. In this case the bound
$2|E(H)|\le\alpha|V(H)|^2$ holds for every subgraph
$H$ of $J$ by simplicity. In either case,
\(    2|E(J[C\cap W])|
    \le\min\{kw,\alpha w^2\}
\)
by~\eqref{eq:jgraph3.1} and the preceding edge bound.
Summing the degrees in $J$ over $C\cap W$ therefore
gives
\(
    T\ge qw-\min\{kw,\alpha w^2\}-e.
\)
Substituting $B=2k\ell-T$ yields
\begin{equation}\label{eq:lsquarebigp3.6}
\begin{aligned}
    \ell^2-(1-e/q)B
    &\ge P+e(B/q-1),\\
    P&=(\ell-k)^2-k^2
       +w\bigl(q-\min\{k,\alpha w\}\bigr).
\end{aligned}
\end{equation}
By~\eqref{eq:bigbrhoweight3.5}, it suffices to show that
$P+e(B/q-1)\ge0$, since this implies
\(
    a_C\ge\frac{e}{q}+\frac{\ell^2}{B}\ge1.
\)

Suppose first that $q\ge2k$. If $w\ge k$, then
\(    w(q-k)\ge k^2\),
so $P\ge0$. If $w<k$, then
$\ell-k\ge k-w\ge0$, and
\[
\begin{aligned}
    P=(\ell-k)^2-k^2+w(q-w)\ge(\ell-k)^2-(k-w)^2\ge0.
\end{aligned}
\]
Since $B\ge q$, both cases give
$P+e(B/q-1)\ge0$. This part of the proof requires no restriction on
$\omega(G)$ and applies in particular when
$k=\lfloor(r+1)/3\rfloor$, yielding
$1+\lfloor(r+1)/3\rfloor$ matchings.

\stephead{Using the clique bound.}
Suppose that $q<2k$, so that $q=(1+\alpha)k$.
If $w\ge k/\alpha$, then \(
    w(q-k)=\alpha kw\ge k^2\), 
and consequently $P\ge0$. Since $B\ge q$, this
gives the desired inequality. Suppose that $w<k/\alpha$, and set \(h=\frac{k}{\alpha}-w>0\) and \(u=\frac{q}{\alpha}-n\). 
Then $\min\{k,\alpha w\}=\alpha w$ and
$\ell=k+h-u$. Substituting these expressions into
\eqref{eq:lsquarebigp3.6} gives
\[
\begin{aligned}
    P=(h-u)^2-k^2
      +\left(\frac{k}{\alpha}-h\right)
       (\alpha k+\alpha h)=(1-\alpha)h(k+h)-2uh+u^2.
\end{aligned}
\]

If $u\le0$, all three terms in the last expression
are nonnegative. Suppose that $u>0$. By~\eqref{eq:eqnlalpha3.4},
\(
    \alpha un=n(q-\alpha n)
    \le\ell+e<2n
\), where the strict inequality follows from $\ell\le n$ and $e<q\le n$. In particular, $u<2/\alpha$.
Substituting $\alpha n=q-\alpha u$ and
$\ell=k+h-u$ into $\alpha un\le\ell+e$ yields
\((q+1-\alpha u)u\le k+h+e\). 
Multiplying both sides by $(1-\alpha)h$ and adding
$u^2-2uh$ gives
\begin{equation}\label{eq:hehualpha3.7}
\begin{aligned}
    P+(1-\alpha)he
    &\ge hu\bigl[(1-\alpha)(q+1-\alpha u)-2\bigr]
       +u^2.
\end{aligned}
\end{equation}

Recall that $(1-\alpha)k=2k-q$ is a positive integer.
If $(1-\alpha)k\ge2$, then $\alpha u<2$ gives
\[
    (1-\alpha)(q+1-\alpha u)
    >\frac{2(q-1)}{k}\ge2.
\]
If $(1-\alpha)k=1$, then $q+1=2k$, and the
right-hand side of~\eqref{eq:hehualpha3.7} becomes
\(
    u^2\left(1-\frac{\alpha h}{k}\right)\ge0
\), 
since $h\le k/\alpha$. In either case,
\(
    P+(1-\alpha)he\ge0.
\) 
It remains to show that
\(
    \frac{B}{q}-1\ge(1-\alpha)h.
\)
Using $h=\ell-k+u$, $q=(1+\alpha)k$,
\eqref{eq:bigbrhoweight3.5} and $\ell\ge q-k=\alpha k$, we obtain
\[
\begin{aligned}
    \frac{B}{q}-1-(1-\alpha)h
    &\ge \frac{(k+1)\ell}{q}-1
         -(1-\alpha)(\ell-k+u)\\
    &=\frac{k\alpha^2+1}{q}\ell
      -1+(1-\alpha)(k-u)\\
    &\ge\frac{\alpha^2(k\alpha-1)}{1+\alpha}
      +(1-\alpha)(k-1-u).
\end{aligned}
\]
Since $\alpha\ge1/2$ and $k\ge3$, the first term
in the last expression is nonnegative. To estimate the
second term, consider the following cases. 
If $k\ge5$, then $u<2/\alpha\le4\le k-1$.
If $k=4$, then $q\in\{6,7\}$ and
$\alpha\in\{1/2,3/4\}$. For $\alpha=3/4$,
we have $u<8/3<3$. For $\alpha=1/2$,
$u=12-n$ is an integer less than four, so $u\le3$.
If $k=3$, then $q=5$ and $\alpha=2/3$. Since
$n\ge q=5$, we have $u=15/2-n\le5/2$. In this case,
\[
    \frac{\alpha^2(k\alpha-1)}{1+\alpha}
    +(1-\alpha)(k-1-u)
    \ge\frac{4}{15}-\frac16>0.
\]

In all cases, $B/q-1\ge(1-\alpha)h$. Combining
\eqref{eq:lsquarebigp3.6} and~\eqref{eq:hehualpha3.7} gives
\[
\begin{aligned}
    \ell^2-(1-e/q)B
    &\ge P+e(B/q-1)\ge P+(1-\alpha)he\ge0.
\end{aligned}
\]
Consequently, $a_C\ge e/q+\ell^2/B\ge1$. 

Thus $a_C\ge1$ for every reachable component $C$.
Together with the label weight bound established in
Section~\ref{subsec:replacematch}, this verifies condition~(1)
of Lemma~\ref{lem:weightindeprep}.

Finally, we apply the replacement procedure of
Section~\ref{subsec:replacematch} to each of the $k+1$ matchings
in turn, relabeling the matching to be replaced as
$M_p$ at each step. Each replacement is maximal in $G$,
preserves the admissibility and optimality of the packing,
and leaves all other matchings unchanged. After all
$k+1$ replacements, every matching is maximal in $G$,
as required.
\end{proof}

\subsection{An improved packing bound for
\texorpdfstring{$r\equiv1\pmod3$}{r congruent to 1 modulo 3}}
\label{subsec:ronemodtri}
When $r=3k-2$, the general bound without a restriction
on the clique number guarantees $k$ matchings. The
following proposition gives one additional matching
under a restriction on the number of vertex-disjoint
cliques of order $2k-1$. The only components that may
have positive weight deficit are certain cliques of
this order. The strict inequality in Lemma~\ref{lem:weightindeprep}
allows up to $2k-1$ such components in a single
replacement.

\Needspace{4\baselineskip}
\begin{proposition}\label{prop:rmodtri}
Let $k\ge3$ be an integer and let $r=3k-2$. Every
$r$-regular graph $G$ containing no $2k$ vertex-disjoint
copies of $K_{2k-1}$ admits a maximal packing of
$k+1$ matchings whose total size is maximum among all
admissible packings of $k+1$ matchings.
\end{proposition}
\begin{proof}
By Lemma~\ref{lem:padmisspack}, $G$ admits an admissible
packing of $k+1$ matchings. We begin with an optimal such packing
and use the notation and weights of
Sections~\ref{subsec:replacematch} and~\ref{subsec:genewegboud}. In this case,
$q=2k-1$.
The verification of condition~(2) of Lemma~\ref{lem:weightindeprep}
is unchanged. To estimate the weight deficit of a
reachable component $C$, it suffices, as before, to
consider $e<q$ and $t(x)\le k-1$ for every candidate
$x\in C$.
The estimate for singleton components in
Section~\ref{subsec:genewegboud} applies, since $q(q-1)\ge k^2$.
If $3\le n<q$, then $n\le q-2$ because both $n$ and
$q$ are odd. Consequently,
\(
    e\ge n(q-n)\ge2(q-2)\ge q
\),
contrary to $e<q$. It remains to consider $n\ge q$.
The degree count in Section~\ref{subsec:genewegboud} again gives
$\ell\ge q-k$ and
\[
    B\ge(k+1)\ell\ge q,\qquad
    \sum_{x\in C\setminus W}\rho(x)
    \ge\frac{\ell^2}{B}.
\]

Let $m=|E(J[C\cap W])|$. Summing the degrees in $J$
over the vertices of $C\cap W$ gives \(T\ge qw-2m-e\).
Since $B=2k\ell-T$, we have
\(\ell^2-(1-e/q)B\ge(\ell-k)^2-k^2+qw-2m+e(B/q-1)\).
As $B\ge q$, the last term is nonnegative.
If $w\ge k+2$, then $\Delta(J[W])\le k$ implies
\(
    qw-2m\ge(k-1)w
    \ge(k-1)(k+2)\ge k^2.
\)
If $w=k+1$, then $\omega(J[W])\le k$ excludes a
clique of order $k+1$, so
\(
    2m\le k(k+1)-2.
\)
It follows that
\(
    qw-2m\ge(k-1)w+2=k^2+1.
\)
In both cases, $\ell^2-(1-e/q)B\ge0$, and hence
$a_C\ge1$.

Suppose that $w\le k$. By simplicity,
\(
    qw-2m\ge qw-w(w-1)=w(2k-w).
\)
If $n\ge2k$, then $\ell-k\ge k-w\ge0$, giving
\(
    \ell^2-(1-e/q)B\ge(\ell-k)^2-k^2+w(2k-w)=(\ell-k)^2-(k-w)^2\ge0.
\)
Again, $a_C\ge1$.
It remains to consider $n=q=2k-1$ and $w\le k$.
If $w=0$ and $e>0$, then $\ell=q$ and
\(
    a_C\ge\frac{\ell}{2k}+\frac{e}{q}
    \ge\frac{2k-1}{2k}+\frac{1}{2k-1}>1.
\)

Suppose that $w>0$. Each vertex of $C\cap W$ has
degree $q$ in $J$ and at most $q-1$ neighbors in $C$.
Thus each such vertex has at least one neighbor in $S$,
so $e\ge w$. Let $z=e-w\ge0$. Since
\( T\ge w(2k-w)-e\) and \(\ell=2k-1-w\),
we obtain 
\(
    B=2k\ell-T\le2k\ell-w(2k-w)+w+z=\ell(\ell+1)+z.
\)
Moreover, $q-e=\ell-z>0$. Therefore,
\[
\begin{aligned}
    (1-e/q)B
    \le\frac{\ell-z}{q}
        \bigl(\ell(\ell+1)+z\bigr)=\frac{\ell^2(\ell+1)-\ell^2z-z^2}{q}\le\frac{\ell^2(\ell+1)}{q}\le\ell^2,
\end{aligned}
\]
where the last inequality follows from
$\ell+1\le q$, since $w\ge1$.
Consequently, $a_C\ge1$.

The only remaining case is $n=q$ and $w=e=0$.
Every vertex of $C$ is ordinary and has degree $q-1$
in $J$. Since $e=0$, all these neighbors belong to $C$.
Thus $J[C]$ is a complete graph of order $2k-1$.
Moreover, $t(x)=0$ for every $x\in C$, and $L_C$ is
empty. So, \(
    a_C=\frac{2k-1}{2k}
    \) and \( (1-a_C)_+=\frac{1}{2k}.\)

For any fixed replacement step, these components are
pairwise vertex-disjoint and each induces a copy of
$K_{2k-1}$ in $G$. By hypothesis, there are at most
$2k-1$ such components. Their total weight deficit
therefore satisfies
\[
    \sum_{C\in\boldsymbol{\mathcal R}}(1-a_C)_+
    \le\frac{2k-1}{2k}<1.
\]
Together with the label weight bound, this verifies
condition~(1) of Lemma~\ref{lem:weightindeprep}.

Applying Lemma~\ref{lem:weightindeprep} and the replacement procedure
of Section~\ref{subsec:replacematch} to each matching in turn yields
an optimal admissible packing of $k+1$ matchings, each
maximal in $G$.
\end{proof}

\section{Four maximal matchings in six-regular graphs}
\label{sec:fourmaxmatdsix}
For six-regular graphs, Theorem~\ref{thm:pmaxpack}
guarantees a maximal packing of three matchings.
In seeking a fourth matching, we encounter certain
components of order five in which each of the four
ordinary candidates $x$ satisfies $t(x)=1$. For
$k=3$, the general weight assignment in
Section~\ref{subsec:genewegboud} gives each such
candidate weight $1/5$. Since no label is available,
the total weight of each such component is only
$4/5$. Five such components would already give a
total deficit of one, violating condition~(1) of
Lemma~\ref{lem:weightindeprep}.

To overcome this difficulty, we either increase the
weight of each ordinary candidate to $1/4$ or make
the fifth vertex available as an additional candidate
by interchanging the color of the matching being
replaced with that of another matching along an
alternating path. If the latter matching is already
maximal, it remains maximal after the exchange.

\begin{proof}[Proof of Theorem~\ref{thm:sixfourpack}]
By Lemma~\ref{lem:padmisspack}, there exists an admissible packing
of four matchings. Choose an optimal such packing
$(M_1,M_2,M_3,M_4)$ and adopt the notation of
Section~\ref{subsec:replacematch}, with $p=4$, $k=3$ and $q=4$.
Our aim is to make $M_4$ maximal in $G$ while preserving
the admissibility and optimality of the packing.
The construction allows exchanges between $M_1$ and $M_4$
and leaves $M_2$ and $M_3$ unchanged.

\stephead{Making the center of a wheel available.}
In the notation of Section~\ref{subsec:genewegboud}, a reachable
component $C$ is called a \emph{wheel} if
\(e=0\), \(w=1\) and \(\ell=4\).
The unique vertex $z\in C\cap W$ has degree four in $J$
and is adjacent to all four ordinary vertices of $C$.
Each ordinary vertex has degree three in $J$ and hence
exactly two neighbors among the other ordinary vertices
of $C$. These four vertices therefore induce a $4$-cycle
in $J$. We call $z$ the \emph{center} of the wheel and
the four ordinary vertices its \emph{rim vertices}.

Since $M_2$ and $M_3$ remain unchanged, a center can
be left unmatched by $M_4$ only if it belongs to $D_1$.
The verification of the explosion condition below shows
that it suffices to consider such centers.

A rim vertex $x$ is \emph{marked} if $z\in D_1$ and the
neighbors of $x$ along the edges of colors $2$ and $3$
are both ordinary candidates with $t=0$. A wheel is
\emph{marked} if it contains at least one marked rim
vertex. In each marked wheel $C$, fix a marked rim
vertex $x_C$ and include the center $z_C$ among the
candidates of $C$. For each candidate $b$, define its \emph{base} by
\[
    b^*=
    \begin{cases}
        b,   & \text{if }b\text{ is ordinary},\\
        x_C, & \text{if }b=z_C\text{ for a marked wheel }C.
    \end{cases}
\]
In particular, every base is an ordinary candidate.

To leave $z_C$ unmatched by $M_4$, first choose a
replacement for $M_4$ that leaves $x_C$ unmatched.
Such a replacement exists by Section~\ref{subsec:replacematch}.
With $M_4$ denoting the replacement, the edge $x_Cz_C$
is unused, since it belongs to $J$ and $x_C$ is unmatched
by $M_4$. As $z_C\in D_1$, Lemma~\ref{lem:dineighbor} implies
that $x_C$ and $z_C$ are the endpoints of the same
alternating path in $M_1\cup M_4$. 
Interchanging colors $1$ and $4$ along this path replaces
$z_C$ by $x_C$ in $D_1$ and $x_C$ by $z_C$ in $D_4$.
If a replacement leaves the bases of several selected
centers unmatched, the corresponding alternating paths
are distinct components of $M_1\cup M_4$, since their
endpoint pairs are disjoint. The exchanges can therefore
be performed simultaneously.
These exchanges preserve the union of the four matchings
and the number of matchings covering each vertex.
Consequently, both admissibility and optimality are
preserved.

\stephead{Preserving the maximality of $M_1$.}
Suppose that $D_1$ is independent in $G$ before the
exchanges. We show that it remains independent afterwards.
Let $x_C$ be a vertex entering $D_1$. Its only neighbor
in $W$ along an edge of $J$ is $z_C$, which leaves
$D_1$. Its neighbor along the edge of color $1$ before
the exchanges is covered by $M_1$, and its neighbors
along the edges of colors $2$ and $3$ are ordinary by
the definition of a marked vertex. Thus $x_C$ has no
neighbor among the vertices retained in $D_1$.
Consider two distinct vertices $x_C$ and $x_{C'}$
entering $D_1$. They are not adjacent in $J$, since
they belong to distinct components of $J-S$. Moreover,
\(
    t(x_C)=t(x_{C'})=1.
\)
They cannot be joined by an edge of color $2$ or $3$,
since every marked rim vertex has neighbors with $t=0$
along the edges of these colors.

Suppose that $x_Cx_{C'}\in M_1$. The replacement before
the exchanges leaves both $x_C$ and $x_{C'}$ unmatched
by $M_4$. Thus $x_Cx_{C'}$ is a conflict edge of color
$1$ in the sense of Section~\ref{subsec:replacematch}. However,
$x_C$ has a neighbor $z_C\in D_1$ in $J$, so the
color exclusion established before~\eqref{eq:tx3.2}
rules out such a conflict.
It follows that the vertices entering $D_1$ are pairwise
nonadjacent and have no neighbors among the vertices
retained in $D_1$. Hence $D_1$ remains independent,
and $M_1$ remains maximal whenever it was maximal before
the exchanges.

\stephead{The augmented conflict graph.}
We enlarge the conflict graph $F$ to include the centers
of marked wheels. Two candidates $a$ and $b$ in distinct
components are adjacent in $F$ if they are adjacent in
$G$ and some replacement for $M_4$ leaves their bases
$a^*$ and $b^*$ simultaneously unmatched.
Every added center belongs to $D_1$ and is therefore
incident with no edge of color $1$. Since every conflict
edge belongs to one of $M_1,M_2,M_3$, an added center
has degree at most two in $F$.
The bounds in~\eqref{eq:tx3.2} continue to hold for all
ordinary candidates in the augmented conflict graph.
It suffices to verify the color exclusion for a conflict
edge $az_C$ of color $i\in\{2,3\}$, where $a$ is an
ordinary candidate and $z_C$ is an added center.

By the definition of $F$, there exists a replacement
leaving both $a$ and $x_C$ unmatched by $M_4$. Perform
only the exchange corresponding to $C$. After this
exchange, both $a$ and $z_C$ are unmatched by $M_4$,
whereas $M_i$, $D_i$ and the set of unused edges are
unchanged. Suppose that $a$ has a neighbor $y\in D_i$ in $J$.
The edge $ay$ was unused before the exchange and remains
unused afterwards. By Lemma~\ref{lem:dineighbor}, the alternating
path in $M_i\cup M_4$ starting at $a$ must end at $y$.
However, this path consists of the single edge $az_C$,
and $z_C\notin D_i$. This contradiction establishes
the required color exclusion. Consequently, every
ordinary candidate $x$ satisfies \(t(x)\le3\) and \(d_F(x)\le3-t(x)\). 

\stephead{Vertex weights and the explosion condition.}
Retain the label weights defined in~\eqref{eq:labelweight3.3}.
In each wheel, distribute total weight one equally among
its candidates. Thus each candidate receives weight $1/5$
in a marked wheel and $1/4$ in an unmarked wheel.
For candidates outside wheels, define the vertex weights
as follows:
\[
\begin{array}{c|cccc}
 t(x) & 0 & 1 & 2 & 3\\ \hline
 \rho(x) & 2/15 & 7/30 & 13/45 & 1
\end{array}
\]

Let $F'$ be an arbitrary nonempty subgraph of the
augmented conflict graph $F$ without isolated vertices.
All degrees and neighborhoods in the verification of
condition~(2) of Lemma~\ref{lem:weightindeprep} are taken in $F'$. Every added center has degree at most two, and every
ordinary candidate $x$ has degree at most $3-t(x)$.
In particular, a vertex of degree three must be an
ordinary candidate with $t=0$. Since all rim vertices
have $t=1$, every vertex of degree three has weight
$2/15$. Candidates with $t=3$ are isolated in $F$ and
therefore do not belong to $F'$. Thus every
vertex of $F'$ has weight at most $13/45$.
Suppose first that $F'$ contains a vertex $u$ of
degree one, and let $v$ be its unique neighbor.
If $d_{F'}(v)\le2$, then
\(
    |N_{F'}[u]\cup N_{F'}[v]|\le3
\)
and the total weight of these vertices is at most
$3\cdot(13/45)<1$. If $d_{F'}(v)=3$, the explosion at
$uv$ removes at most four vertices, one of which is
$v$ of weight $2/15$. The total weight removed is
therefore at most
\(    3\cdot\frac{13}{45}+\frac{2}{15}=1.\)

Suppose now that $\delta(F')\ge2$. Every ordinary
candidate in $F'$ satisfies $t\le1$, and all vertex
weights are at most $1/4$.
If two vertices of degree two are adjacent, exploding
the edge between them removes at most four vertices
of total weight at most one. If $F'$ is cubic, an
explosion at any edge removes at most six vertices
of total weight at most $6(2/15)<1$.
It remains to consider the case in which $F'$ contains
vertices of degree two but no two of them are adjacent.
Every vertex $u$ of degree two then has two neighbors
of degree three. 
Suppose that one of these neighbors,
say $v$, has a neighbor $x$ of weight at most $7/30$.
Consider the explosion at $uv$.
If at most four vertices are removed, their total
weight is at most one. Otherwise, exactly five vertices
are removed. Let $v'$ be the other neighbor of $u$.
The vertices $v$, $v'$ and $x$ are distinct, since
$u$ and $v$ have no common neighbor when the explosion
removes five vertices. Both $v$ and $v'$ have degree
three and hence weight $2/15$. The total weight removed
is therefore at most
\(
    2\cdot\frac{2}{15}
    +\frac{7}{30}
    +2\cdot\frac14=1.
\)

Suppose that no such edge $uv$ exists. Then every
vertex of degree three adjacent to a vertex of degree
two has all its neighbors of weight greater than $7/30$.
By the weight assignment, these neighbors must have
weight $1/4$ and must be rim vertices of unmarked wheels.
In particular, they all have degree two.
Consider a connected component of $F'$ containing a
vertex of degree two. The preceding observations imply
that this component is bipartite, with one part $A$
consisting of vertices of degree two and the other
part $B$ consisting of vertices of degree three.
Counting edges gives
\(
    2|A|=3|B|,
\)
so $|A|>|B|$.
Since the edges of color $1$ form a matching, at least
one vertex $x\in A$ is incident with no edge of color
$1$ in $F'$. Its two incident edges must therefore
have colors $2$ and $3$. Let $z$ be the center of
the wheel containing $x$. Since $z$ is the unique
neighbor of $x$ in $W$ in the graph $J$, the color
exclusion established above implies that $z\in D_1$.

Both neighbors of $x$ in $F'$ have degree three and
are therefore ordinary candidates with $t=0$. Thus
$x$ satisfies the definition of a marked rim vertex,
contradicting the fact that its wheel is unmarked.
This completes the verification of condition~(2) of
Lemma~\ref{lem:weightindeprep}.

\stephead{The total weight of a component.}
Every wheel has total weight one, and every component
containing a candidate with $t=3$ has total weight at
least one. It therefore suffices to consider a reachable
component $C$ that is not a wheel and in which every
candidate satisfies $t\le2$.
Recall that $n=w+\ell$, where $w=|C\cap W|$ and
$\ell=|C\setminus W|$. Summing the degrees in $J$ over
the vertices of $C$ gives
\(
    4w+3\ell=2|E(J[C])|+e.
\)
In particular, $\ell+e$ is even. By~\eqref{eq:labelweight3.3},
the labels contribute total weight at least $e/4$.
Let $m=|E(J[C\cap W])|$. The edge cut between
$C\cap W$ and its complement in $J$ has size $4w-2m$.
Each edge of this cut either joins a vertex of
$C\cap W$ to an ordinary vertex of $C$ or leaves $C$.
So,
\begin{equation}\label{eq:tbigpluse4.1}
    T+e\ge4w-2m\ge
    \begin{cases}
        4, & w=1,\\
        6, & w\ge2.
    \end{cases}
\end{equation}

To verify the second inequality, note that for
$w=2,3,4,5$, the corresponding upper bounds on $m$
are $1,3,5,7$, respectively. These follow from
simplicity and the bounds $\Delta(J[W])\le3$ and
$\omega(J[W])\le3$ in~\eqref{eq:jgraph3.1}.
For $w\ge6$, the inequality $2m\le3w$ gives
$4w-2m\ge w\ge6$.
Since every candidate has weight at least $2/15$,
\(
    a_C\ge\frac{2\ell}{15}+\frac e4.
\)
If $\ell+e\ge8$, then
\(
    a_C\ge\frac{2(\ell+e)}{15}
    \ge\frac{16}{15}>1.
\)
If $\ell+e=6$ and $e\ge2$, then
\(
    a_C\ge\frac{2(6-e)}{15}+\frac e4
    =\frac45+\frac{7e}{60}>1.
\)

Suppose that $(\ell,e)=(5,1)$. If some candidate
has $t>0$, then
\(
    a_C\ge4\cdot\frac{2}{15}
    +\frac{7}{30}+\frac14>1.
\)
Otherwise, every candidate has $t=0$. Since $C$ is
connected and contains ordinary vertices, this forces
$w=0$. Moreover, the unique edge leaving $C$ has its
other endpoint at an ordinary vertex of $S$, which
has degree three in $J$. Its contribution to the
label weight is therefore $1/3$, giving
\(
    a_C=5\cdot\frac{2}{15}+\frac13=1.
\)
Suppose that $(\ell,e)=(6,0)$. Since $n=w+\ell$
is odd, $w\ge1$. By~\eqref{eq:tbigpluse4.1}, $T\ge4$.
As every candidate satisfies $t\le2$, at least two
candidates have positive $t$. So,
\(
    a_C\ge4\cdot\frac{2}{15}
    +2\cdot\frac{7}{30}=1.
\)

It remains to consider $\ell+e\le4$.
Suppose first that $C$ is a singleton. If its unique
vertex lies in $W$, then $e=4$, so the label weight
alone is at least one. Otherwise, let $x$ be its unique
ordinary vertex and let $t=t(x)$. The total label
weight is
\(
    \frac{3-t}{3}+\frac t4=1-\frac{t}{12}.
\)
Since $\rho(x)\ge t/12$ for $0\le t\le2$, it follows
that $a_C\ge1$.
If $n=3$, then
\(
    |E(J[C])|
    =\frac{12-\ell-e}{2}\ge4,
\)
contrary to the simplicity of $J$. Since $n$ is odd,
every remaining component has order at least five.
The inequalities $n\ge5$ and $\ell+e\le4$ imply
$w\ge1$. If $w=1$, then necessarily $\ell=4$ and
$e=0$, so $C$ is a wheel, a case already considered.
Thus $w\ge2$. By~\eqref{eq:tbigpluse4.1},
\(
    6\le T+e\le2\ell+e\le2(\ell+e).
\)
It follows that $\ell+e\ge3$. Since $\ell+e$ is even
and at most four, necessarily $\ell+e=4$.

For $0\le t(x)\le2$, the assigned weights satisfy
\[
    \rho(x)\ge\frac{2}{15}+\frac{7t(x)}{90}.
\]
Using $\ell=4-e$ and $T\ge6-e$, we obtain
\[
\begin{aligned}
    a_C\ge\frac e4+\frac{2\ell}{15}+\frac{7T}{90}\ge\frac e4+\frac{2(4-e)}{15}
       +\frac{7(6-e)}{90}=1+\frac{7e}{180}\ge1.
\end{aligned}
\]
This proves that $a_C\ge1$ for every reachable
component $C$. Together with the label weight bound
in Section~\ref{subsec:replacematch}, this verifies condition~(1)
of Lemma~\ref{lem:weightindeprep}.

\stephead{Completing the replacement.}
We now apply Lemma~\ref{lem:weightindeprep} to the augmented
conflict graph and augment the resulting partial
incidence matching as in Section~\ref{subsec:replacematch}.
Every unpaired component is represented by a candidate.
In each such component, leave the base of its selected
representative unmatched and complete the matching
using factor-criticality. Since all bases are ordinary,
this yields a replacement for $M_4$ covering $W$.

For each unpaired component represented by a center,
perform the corresponding alternating path exchange
between colors $1$ and $4$. After these exchanges,
$D_4$ consists precisely of the selected representatives
of the unpaired components.

Suppose that two vertices $a,b\in D_4$ are adjacent
in $G$. They belong to distinct components of $J-S$,
and the replacement before the exchanges leaves both
$a^*$ and $b^*$ unmatched. By the definition of the
augmented conflict graph, $ab\in E(F)$, contradicting
the independence of the selected candidates guaranteed
by Lemma~\ref{lem:weightindeprep}. Thus $D_4$ is independent in
$G$, and $M_4$ is maximal in $G$.
The resulting packing is admissible and optimal.
Moreover, $M_2$ and $M_3$ are unchanged, and $M_1$
remains maximal if it was maximal before the exchanges.

Finally, we repeat this construction with each of the
other three matchings in turn as the target, relabeling
the colors at each step so that the target matching
has color $4$. Each step preserves admissibility,
optimality and the maximality of all previously treated
matchings. The final packing therefore consists of four
maximal matchings and has maximum total size among all
admissible packings of four matchings.
\end{proof}

\section{Transferring colors from edges to vertices}\label{sec:transfercolor}

We now return to total coloring. Let $G$ be a six-regular graph
and let $(M_1,\ldots,M_4)$ be a maximal packing as in
Theorem~\ref{thm:sixfourpack}. In this section and the next, let
\[
    M=\bigcup_{i=1}^4 M_i,\qquad
    W=\bigcup_{i=1}^4 D(M_i),\qquad H=G-M.
\]
When referring to degrees, we identify an edge set with the
spanning subgraph it defines. Assign a distinct \emph{special}
color to each matching $M_i$ and extend that color to every
vertex of $D(M_i)$. Let $\psi$ and $\lambda$ denote the resulting
colorings of the edges of $M$ and the vertices of $W$, respectively.
Maximality and admissibility ensure that these colorings together
form a proper partial total coloring of $G$. Each vertex of $W$
has degree three in $H$, and every vertex outside $W$ has degree two.

Choose $X\subseteq V(G)\setminus W$ of minimum cardinality such
that $G[A]$ is four-colorable (vertex coloring), where $A=V(G)\setminus(W\cup X)$.
Such a set $X$ is called a \emph{minimum deletion set} for $G-W$.
Let $\varphi$ be a proper vertex coloring of $G[A]$ with the four
\emph{ordinary} colors in $S=\{1,2,3,4\}$, disjoint from the special
colors. For $a\in A$, the color $\varphi(a)$ is the \emph{label}
of $a$. Let $A_i=\varphi^{-1}(i)$ for each $i\in S$. Each $x\in X$ is incident with exactly one edge of each
special color. Assigning a special color to $x$ requires
recoloring the incident edge of that color.

The construction proceeds in two stages. During
\emph{scheduling}, we determine the order of the
transfers and select, for each $x\in X$, the edge
whose special color is to be transferred to $x$.
During \emph{execution}, we assign ordinary colors
to the selected edges and to the edges of $H$.
In particular, the schedule determines the special
color of every vertex of $X$ before any ordinary
color is assigned to an edge.
This section describes how to execute the transfers
and complete the total coloring for a suitable schedule.
Section~\ref{sec:totalcolordegsix} constructs such a
schedule and verifies the conditions required for
its execution.

\subsection{Label requests and representatives}\label{subsec:labelrequest}

When a vertex $x\in X$ requests a label $i\in S$, a
\emph{representative} of this request is a vertex in
$N_G(x)\cap A_i$. The vertex $x$ is the \emph{requester}.
The minimality of $X$ gives the following Hall condition.

\begin{lemma}\label{lem:famreqnotw}
For every independent set $B\subseteq X$ and each $i\in S$,
\[
    |N_G(B)\cap A_i|\ge |B|.
\]
A family of requests admits pairwise distinct representatives
provided that no vertex requests the same label twice and the
vertices requesting each label form an independent set.
\end{lemma}
\begin{proof}
Let $D=N_G(B)\cap A_i$. Retain the labels on $A\setminus D$
and assign label $i$ to every vertex of $B$. This coloring is
proper because $B$ is independent and no vertex of $B$ has a
neighbor in $A_i\setminus D$. The minimality of $X$ gives
\(    |X|\le |(X\setminus B)\cup D|=|X|-|B|+|D|\),
which proves the inequality. For each $i$, the inequality applies
to every subset of the vertices requesting $i$. By Hall's
theorem~\cite{Hall}, these requests admit distinct representatives
in $A_i$. The sets $A_i$ are pairwise disjoint, so the choices for
different labels are compatible.
\end{proof}

In addition to representatives of label requests in
$A$, we use reserved representatives in $W$, which
are chosen to be pairwise distinct in
Section~\ref{sec:totalcolordegsix}. Unless otherwise
specified, the term \emph{representative} includes
both types.

When $x\in X$ \emph{borrows} from $a$ along an edge
$xa\in M$, the special color $\psi(xa)$ is transferred
to $x$ and the edge $xa$ receives an ordinary color
$t_x$. We call $x$ the \emph{borrower} and $a$ the
\emph{receiver}. A representative becomes an external
receiver only when it is selected for a transfer along
an edge of $M$. Scheduling a transfer determines its
receiver and hence the special color of the borrower.
The choice of $t_x$ is deferred until the transfer
is executed.

Let $U\subseteq X$ consist of the vertices not yet scheduled.
During execution, $U$ denotes the corresponding set of vertices
whose transfers have yet to be executed. A representative in
$A\cup W$ is \emph{blocked} if it has a neighbor in $U$ in the
graph $H$, and \emph{ready} otherwise. Each edge of $H$ joining
$U$ to $A\cup W$ defines a \emph{position} at its endpoint outside
$U$. Positions are counted with multiplicity at each vertex.
Distinct blocked representatives require distinct positions.

We distinguish three types of transfers. In an
\emph{individual transfer}, the borrower uses a ready
external receiver. Immediately after an individual
transfer at $x$, another vertex may borrow from $x$
along an edge of $M$, provided that $x$ has no remaining
$H$-neighbor in $U$. We call this an \emph{immediate
internal transfer}.

A \emph{batch} consists of transfers executed
simultaneously to resolve a cyclic dependency.
Each such transfer is called a \emph{batch transfer}.
Internal borrowing within a batch is carried out
simultaneously with the other transfers in the batch
and is not subject to the preceding requirement on
the order of execution.

\subsection{Coloring paths and cycles}\label{subsec:colorpacy}

Fix a schedule and let
\[
    W_1=\{w\in W:N_H(w)\subseteq X\},\qquad W_0=W\setminus W_1.
\]
Choose an inclusion-minimal set $R_0$ of edges of $H-X$ covering
$W_0$. Such a set exists because each vertex of $W_0$ has an
$H$-neighbor outside $X$. By minimality, each edge of $R_0$ has
an endpoint in $W_0$ incident with no other edge of $R_0$.
The nontrivial components of $R_0$ are therefore stars whose
leaves belong to $W_0$. For a star consisting of a single edge,
choose its endpoint in $A$ as the center if it has one, and
either endpoint otherwise.

For each $w\in W_1$, include in $R_1$ the edge
joining $w$ to the first of its $H$-neighbors in
the prescribed execution order. This choice is
unambiguous because no vertex in a batch has an
$H$-neighbor in $W$, and all transfers outside
batches are executed successively.

Throughout the transfer procedure, let $F=H-(R_0\cup R_1)$.
Each edge of $R_1$ joins a vertex of $X$ to a vertex
of $W_1$. Every vertex of $W_1$ is incident with
exactly one edge of $R_1$ and no edge of $R_0$, and
thus has degree two in $F$. Since every vertex of $W$
loses at least one incident edge, $\Delta(F)\le2$.
Each nontrivial component of $F$ is a path or a cycle.
For the purpose of coloring the edges of $F$, each
vertex of degree two in $F$ has one prescribed
ordinary color to avoid once its restriction is known.
This is the label at a vertex of $A$, the color of
the removed edge at a vertex of $W$, or $t_x$ at
a vertex $x\in X$. At a ready external receiver or the receiver of an
immediate internal transfer, the color of the edge
joining the receiver to its borrower is chosen after
all incident edges of $H$ have been colored. The
remaining cases involving simultaneous color choices
within a batch are described in
Section~\ref{subsec:localcolor}.

A \emph{segment} is a nontrivial path component of the
subgraph of $F$ formed by its uncolored edges. At an
endpoint of an original path of $F$, the two excluded
ordinary colors form its \emph{record}. For a vertex in
$A$, these are its label and the color of the removed
edge incident with it. For a vertex in $W$, they are
the colors of the two removed edges incident with it.
For a vertex $x\in X$, they are $t_x$ and the color
of the removed edge incident with $x$. When an edge
is colored at a vertex of degree two in $F$ and the
other incident edge remains uncolored, the record at
the new endpoint of the resulting segment consists of
the forbidden color and the color just used.
A restriction or record is known once all its defining
colors have been determined.

For $P\in\binom{S}{2}$, let $\sigma(P)=S\setminus P$.
We maintain the following invariant for each segment
of length $k$ whose end records $P$ and $Q$ are both
known:
\begin{equation}\label{eq:invarybigq5.1}
    Q\ne\sigma^k(P).
\end{equation}
Since $\sigma^2$ is the identity, the two records must
differ when $k$ is even and intersect when $k$ is odd.
The same conditions hold for their complementary
two-element lists.

\begin{lemma}\label{lem:invarqpacycolor}
The edges of $R_0$ can be colored to establish
\eqref{eq:invarybigq5.1} while respecting all known
restrictions. Suppose that the current partial coloring respects
all known restrictions and satisfies
\eqref{eq:invarybigq5.1} on every segment whose end
records are both known. Let $C$ be a nontrivial
component of $F$. The following operations preserve
both conditions.
\begin{enumerate}
\item[(i)] If $C$ is a path or a partially colored
cycle, any uncolored edge of $C$ whose endpoint
restrictions are both known can be colored.

\item[(ii)] If $C$ is an entirely uncolored cycle,
the coloring can begin at any three consecutive
vertices of $C$ whose forbidden colors are known.
\end{enumerate}
\end{lemma}
\begin{proof}
Initially, only a star center can have a known end record.
Each leaf belongs to $W_0$ and has degree two in $F$, and
the colors $t_x$ and the colors of the edges of $R_1$ are
still undetermined. A center in $A$ with one removed edge
admits three records, one for each color other than its
label. A center in $W_0$ with two removed edges admits all
six records. The leaves impose no ordinary color restriction
on the star edges. Each center with an end record belongs
to just one path. If both ends have records, a choice at
one end excludes only one pair at the other. The choices
can thus be made independently for different paths. At
each remaining center, give the star edges distinct colors,
avoiding the label of the center if it lies in $A$.

Consider an edge whose coloring splits an uncolored segment
of length $k$ into two pieces of lengths $i$ and $j$, where
$k=i+j+1$. Let $P$ and $Q$ denote the left and right end
records when known. If $i=0$, the left endpoint excludes
the two colors in $P$. If $i>0$, let $p$ be the forbidden
color at the left endpoint of the edge. When $P$ is known,
a proposed color $a\ne p$ violates the invariant on the
left precisely when
\( \{p,a\}=\sigma^i(P)\).
An unknown far record imposes no additional restriction.
Thus each side excludes at most two colors. Whenever two
colors are excluded on a side, they form the pair
$\sigma^i(P)$ on the left or $\sigma^j(Q)$ on the right.
Failure would require both records to be known and the
two pairs to be complementary. This would give
$\sigma^j(Q)=\sigma^{i+1}(P)$ and hence
$Q=\sigma^{i+j+1}(P)$, contrary to~\eqref{eq:invarybigq5.1}.

On an even cycle, color an edge between two of the given
vertices, avoiding both forbidden colors. The resulting
records intersect in the color just used, and the remaining
path has odd length. On an odd cycle, if two consecutive
vertices among the three have different forbidden colors,
color their common edge avoiding both colors. The new
records differ and the remaining path has even length.
If all three forbidden colors coincide, give the two
intervening edges distinct colors avoiding the common
forbidden color. Both records contain that forbidden color,
and the remaining path has odd length.
\end{proof}

\subsection{Individual and simultaneous transfers}\label{subsec:simindivtransf}

\stephead{An individual transfer.}
Suppose that $x$ borrows from a ready receiver
$a\in A\cup W$. The restrictions at $a$ and all its
$H$-neighbors are known. The restrictions at vertices
of $A\cup W_0$ are determined by the prescribed labels
in $A$ and the initial coloring of $R_0$. Since $a$ is
ready, each of its $H$-neighbors in $X$ has already
executed its transfer. No $H$-neighbor of $a$ belongs
to $W_1$, since every $H$-neighbor of a vertex in $W_1$
belongs to $X$, whereas $a\notin X$. If $a\in W_1$,
all its $H$-neighbors have already executed their
transfers, and its incident edge in $R_1$ has been
colored.

Apply Lemma~\ref{lem:invarqpacycolor} to color the
remaining edges of $F$ incident with $a$. If $a$ lies
on an entirely uncolored cycle, begin with $a$ and
its two neighbors on the cycle. The edges of $H$
incident with $a$, together with its label when
$a\in A$, use exactly three distinct ordinary colors.
The fourth color is $t_x$.

Both edges of $H$ incident with $x$ are still uncolored.
Since $x\in X$ and $R_0\subseteq E(H-X)$, neither edge
belongs to $R_0$. No edge of $F$ incident with $x$
could have been colored earlier, since the restriction
at $x$ was unknown. By the definition of $R_1$, each edge of $R_1$
incident with $x$ is to be colored during the
transfer at $x$.

The color $t_x$ is now forbidden at $x$. If exactly
one of these edges belongs to $R_1$, choose its color
from $S\setminus\{t_x\}$. When the opposite record is
known, at most one of the three choices violates
\eqref{eq:invarybigq5.1} at the new record. If both
edges belong to $R_1$, assign them distinct colors
different from $t_x$. If neither belongs to $R_1$,
then $x$ has degree two in $F$ and no record is
created. For each newly colored edge $xw\in R_1$, the transfers
at the other two $H$-neighbors of $w$ occur later in
the prescribed execution order. The two edges of $F$
incident with $w$ therefore remain uncolored, and $w$
acquires a forbidden color but no end record.

\stephead{An immediate internal transfer.}
Suppose that a second vertex borrows from $x$ immediately
after the preceding transfer. Before coloring the internal
edge, complete the coloring of the edges of $H$ incident
with $x$. All neighboring restrictions are known because
every $H$-neighbor of $x$ in $X$ has already executed
its transfer. In particular,
the removed edge at each $H$-neighbor in $W_1$ was colored
either earlier or during the transfer at $x$. As above,
Lemma~\ref{lem:invarqpacycolor} applies. The two edges of $H$ at $x$
and the external borrowing edge use three distinct ordinary
colors. Assign the fourth to the internal borrowing edge
and apply the preceding rule at the second vertex.

\stephead{A batch.}
At the start of a batch, the remaining vertices of $U$
must be partitioned into groups of the following types.
Every $H$-neighbor of $U$ outside $U$ must lie in $A$,
and all positions must occur at distinct vertices.

\begin{itemize}
\item A \emph{matching pair} consists of two vertices
joined by an edge of $M$, each of which is the internal
vertex of a separate two-edge path in $H$ with both
endpoints in $A$. The requester borrows externally,
and its mate borrows from the requester. Both transfers
are executed simultaneously as part of the batch.

\item A \emph{path pair} consists of the two internal
vertices of a three-edge path in $H$ with both endpoints
in $A$. Both borrow externally.

\item A \emph{triple} consists of the three internal
vertices of a four-edge path in $H$ with both endpoints
in $A$. All three borrow externally, and the middle
vertex uses a ready receiver.
\end{itemize}

A batch consists of the groups on a directed cycle. An arc
from one group to the next represents a transfer from a
position of the latter group to a borrower in the former.
A matching pair receives its incoming arc at a position of
the mate and sends its outgoing arc from the requester.
At a path pair or a triple, the two arcs use the ends of
the group. A passage is \emph{straight} if the arcs use
the same end and a \emph{turn} if they use different ends.
A loop is allowed between distinct ends. All other external
receivers used by the groups on the cycle must be ready.

Before executing a batch, color all remaining edges of
$F$ whose endpoint restrictions are both known. All
restrictions at vertices of $W_1$ are known because
no vertex of $U$ has an $H$-neighbor in $W$.
Lemma~\ref{lem:invarqpacycolor} applies directly to
paths and partially colored cycles. On an entirely
uncolored cycle meeting $U$, each gap between successive
blocks of vertices of $U$ contains at least two vertices
with known restrictions, since the positions occur at
distinct vertices. A gap of at least three vertices
permits a start by Lemma~\ref{lem:invarqpacycolor}.
In a gap of two, the two vertices are adjacent members
of $A$ with different labels. Coloring their common
edge as in the proof of the lemma works for either
parity of the cycle. On a cycle disjoint from $U$,
all restrictions are known.

Each path defining a group is now a segment in the
sense of Section~\ref{subsec:colorpacy}. Every edge
of such a path is incident with a vertex of $U$ and
belongs to neither $R_0$ nor $R_1$. All these edges
remain uncolored because the restrictions at the
vertices of $U$ are still unknown. Since the positions
occur at distinct vertices, each endpoint of the path
has exactly one $H$-neighbor in $U$. Its other incident
edge in $H$ has already been colored.

Each position now has a known record. Its vertex could
not have been a ready receiver at an earlier step,
since it has an $H$-neighbor still in $U$. Nor could
it have been used on an earlier batch cycle, since
the positions at that stage occurred at distinct
vertices. At each position, the label and the color
on the other edge of $H$ exclude two colors. The
remaining two colors form its \emph{list}.
By~\eqref{eq:invarybigq5.1}, the lists at the ends
of a segment differ if its length is even and intersect
if its length is odd.

\subsection{Local color relations}\label{subsec:localcolor}

At each ready external receiver used by the batch, all edges
of $H$ have now been colored, leaving a unique ordinary color
for the borrowing edge. Consider an arc from group $P$ to
group $Q$. The corresponding edge joins a borrower in $P$
to a position of $Q$. At this position, the uncolored segment
edge takes one color from the list and the arc edge takes
the other. The color on the arc edge is the \emph{output}
of $Q$ and the \emph{input} of $P$. Colors thus propagate
in the direction opposite to the arcs.

For a given group, let $h$ be its input and $T$ the list
at the position of its incoming arc. An output in $T$ is
admissible if the segments of the group and any internal
borrowing edge can be colored consistently with $h$ and
that output. A cycle \emph{closes} if the groups admit
compatible choices on all its arcs, including the closing arc.

\begin{lemma}\label{lem:inputadmout}
Every input admits an output. A matching pair or a turn
admits an output common to all inputs. A straight passage
fixes every input in $T$. For a straight path pair, at most
one input outside $T$ can force a unique output. If the two
positions have the same label, any such input must equal
that label.

A cycle closes if some step admits a common output for
both admissible inputs. Otherwise, every step is a bijection
between successive lists. A straight cycle of two groups
closes whenever at least one group is a path pair.
\end{lemma}
\begin{proof}
\stephead{Matching pairs.}
Let $T,R$ be the lists at the ends of the segment containing
the mate, with $T$ at the incoming position. Let $V,V'$ be
the corresponding lists for the requester. Both segments
have length two, giving $T\ne R$ and $V\ne V'$.

For a fixed color $q\in S$ on the internal borrowing edge,
the two segment edges at the mate must receive distinct
colors from $T$ and $R$, both different from $q$. The
unused color in $T$ is the output. The set of possible
outputs is
\[
 B(q)=
 \begin{cases}
    \{q\}, & q\in T,\\
    \{d\}, & q\notin T,\ R=\{q,d\},\ d\in T,\\
    T,     & \text{otherwise}.
 \end{cases}
\]
If $q\in T$, the edge at the incoming position must take
the other color in $T$, and the second edge can take any
color in $R\setminus T$. If $q\notin T$, either choice
for the first edge works unless $R\setminus\{q\}$ consists
of a single color $d\in T$, in which case the second edge
must take $d$.
For a fixed $d\in T$, the equality $B(q)=\{d\}$ requires
either $q=d$ or $R=\{q,d\}$ with $q\notin T$. In particular,
three distinct choices of $q$ together allow both outputs.
Two distinct choices can force the same output only if
the set of these choices is $R$.

At the requester, $q\ne h$ and the two segment edges must
use the colors in $S\setminus\{h,q\}$. If $V$ and $V'$ are
disjoint, $h$ belongs to one list and $q$ can be either
member of the other. At most one of $V,V'$ equals $R$.
At least one of the two possible sets of choices for $q$
therefore allows both outputs, and the other allows at
least one. This gives a common output for all inputs.
If $V$ and $V'$ intersect, let $z$ be the unique color
outside $V\cup V'$. Any two distinct colors in $V\cup V'$
can be assigned one to each list. For $h\ne z$, take
$q=z$. For $h=z$, any of the three other colors can serve
as $q$, allowing both outputs. Every member of $B(z)$
is thus available for all inputs.

\stephead{Turns and straight passages.}
At a turn, the end receiving the incoming arc borrows from
a ready receiver. Its forbidden color is known. By
Lemma~\ref{lem:invarqpacycolor}, the segment edge at the incoming
position can be colored before $h$ is known, fixing the
output while preserving the invariant on the remaining
segment. Once $h$ is known, the lemma completes the coloring.
For a straight passage, apply the lemma after $h$ is known.
If $h\in T$, the incident segment edge must take the other
member of $T$, leaving $h$ as the output.

For a straight path pair, let $z$ be the forbidden color
at the other internal vertex and $R$ the list at the far
position. Suppose that $h\notin T$. For colors $a\in T$
and $g\in R\setminus\{z\}$ on the two outer edges, the
middle edge can be colored precisely when
\(    \{a,g,h,z\}\ne S\).
Both choices of $a$ work if $h=z$ or if $h\in R$, taking
$g=h$ when $h\ne z$ and $h\in R$. They also work if
$z\notin R$, since for each $a$ at most one choice of
$g$ fails.

In the remaining case, $h\notin T\cup R$ and $z\in R$.
Then $g$ is the other member of $R$, and the middle edge
can be colored precisely when $a\in T\cap R$. This
intersection is nonempty by~\eqref{eq:invarybigq5.1}, since the
segment has odd length. A unique output requires
$|T\cap R|=1$, leaving just one color outside $T\cup R$.
If the two positions have the same label, both lists omit
that label, which must then be the unique color outside
their union.

\stephead{Closing a cycle.}
If a step admits a common output for both inputs, choose
that output and propagate the colors against the arcs.
Each subsequent step admits at least one output. On returning
to the initial step, either input is compatible with the
chosen output. Otherwise, at each step the two inputs have
disjoint nonempty images in a two-element list. Each image
is a singleton, and the step is a bijection.

On a straight cycle of two groups, a color common to the
two lists is fixed by both steps. If the lists are disjoint
and both steps are bijections, a path pair would have to
force a unique output for each of two distinct inputs
outside its output list. The preceding analysis excludes
this possibility.
\end{proof}

\begin{lemma}[Execution of a schedule]
\label{lem:executschedule}
Suppose that a schedule assigns exactly one transfer
to each vertex of $X$. Each transfer is an individual
transfer, an immediate internal transfer, or a batch
transfer. Suppose further that the following conditions
hold.
\begin{enumerate}
\item[(a)] The external receivers are pairwise distinct.

\item[(b)] Each individual transfer uses a ready
external receiver.

\item[(c)] Each internal transfer outside a batch
immediately follows the individual transfer at its
receiver. At that time, the receiver has no remaining
$H$-neighbor in $U$.

\item[(d)] At the start of each batch, all vertices
of $U$ are partitioned into groups as specified in
Section~\ref{subsec:simindivtransf},
$N_H(U)\setminus U\subseteq A$, and all positions
occur at distinct vertices. The batch consists of
the groups on a directed cycle satisfying the
prescribed conditions on arcs and receivers.
The internal borrowing edges of matching pairs
in the batch are colored simultaneously with the
other borrowing edges of the batch.

\item[(e)] The prescribed special colors form a proper
vertex coloring of $G[X\cup W]$.
\end{enumerate}
If every batch cycle closes for the lists obtained
during execution, then $G$ admits a proper total
coloring with eight colors.
\end{lemma}
\begin{proof}
We proceed by induction on the number of execution
steps. Each individual transfer, each immediate
internal transfer, and each batch counts as one
execution step. At the beginning of each execution
step, we maintain the following invariants.
\begin{enumerate}
\item[(i)] All restrictions determined so far are respected.
\item[(ii)] Condition~\eqref{eq:invarybigq5.1} holds on every segment
whose end records are both known.
\item[(iii)] Every edge of $H$ incident with a vertex of
$U$ is uncolored.
\end{enumerate}

Initially, color the edges of $R_0$ by
Lemma~\ref{lem:invarqpacycolor}. Conditions~(i) and~(ii) hold by
the lemma, and condition~(iii) holds because
$R_0\subseteq E(H-X)$.

The individual and immediate internal transfers
described in Section~\ref{subsec:simindivtransf}
preserve~(i) and~(ii).
They also preserve~(iii). The restriction at each
vertex of $U$ remains unknown until its transfer is
executed, and an edge of $F$ is colored only when
the restrictions at both endpoints are known.
Each edge of $R_1$ is colored only during the transfer
at its endpoint in $X$.

For a batch, first apply Lemma~\ref{lem:invarqpacycolor}
as in Section~\ref{subsec:simindivtransf}. A compatible
choice of outputs assigns a single color to each arc
edge and permits the completion of all segments of
the groups on the cycle, together with the coloring
of the internal borrowing edges of the matching pairs.

The external receivers used in the batch are pairwise
distinct by condition~(a). A ready receiver cannot
occupy a position of any group, since it has no
$H$-neighbor in $U$ at the start of the batch.
Moreover, the positions used by the arcs of the batch
are distinct from all positions of groups outside
the batch. The simultaneous assignments therefore
introduce no additional color conflicts at external
receivers and leave unchanged the records established
at the positions of the other groups.

No edge of $H$ incident with a vertex of any remaining
group is colored during the execution of the batch.
Thus all three invariants are preserved.

After all transfers have been executed, every edge of
$R_1$ is colored and all restrictions are known.
Lemma~\ref{lem:invarqpacycolor} completes the coloring of the remaining
paths and cycles. At each borrower, the unique incident
edge originally bearing its new special color has been
recolored. The edges retaining special colors still avoid
the prescribed colors at their endpoints in $W$. At each
vertex, the incident edges with ordinary colors have
pairwise distinct colors and avoid the vertex label
whenever one is present. Finally, the vertex colorings
of $G[X\cup W]$ and $G[A]$ are proper and use disjoint
sets of colors. This gives a proper total coloring of $G$.
\end{proof}

\subsection{Choosing a cycle when both ends can send}\label{subsec:cytwendsend}

The following version of the leaf-cycle argument of Wu and
Peng~\cite[Section~5]{WP} will be used in Section~\ref{sec:totalcolordegsix}.
Parallel arcs are allowed. A directed cycle visits distinct
groups except for the repetition of its initial group at
the end.

\Needspace{4\baselineskip}
\begin{lemma}\label{lem:activerecesend}
Consider a nonempty system of groups in which every matching
pair has positive indegree and every other group has one
or two active ends. Each active end receives exactly one
arc and sends at most one. No arc is incident with an
inactive end. Suppose that every loop at a path pair or
a triple is a turn. Then there is a directed cycle through
a matching pair, a directed cycle with a turn, or a straight
directed cycle of length at least two in which at most one
group has two active ends.
\end{lemma}
\begin{proof}
Choose a strongly connected component with no incoming arc
from outside. Such a component exists because contracting
the strongly connected components gives a finite acyclic
digraph. If the chosen component contains a matching pair,
an incoming arc at that pair together with a shortest
return path gives a directed cycle through the pair.

Suppose that the component contains no matching pair.
Counting incoming arcs shows that the number of internal
arcs equals the number of active ends in the component.
Since each active end sends at most one arc, every active
end sends exactly one arc, and all these arcs are internal.

Following each arrival by the departure at the same end
partitions the active ends into directed circuits. If a
circuit visits a group twice before closing, choose a
shortest nonempty proper subwalk of the circuit whose
initial and final groups coincide. Its internal groups
are distinct and differ from the initial group. The
closing arrival and the initial departure use different
ends of that group, giving a directed cycle with a turn.
It remains to consider the case in which all the circuits
are simple straight cycles. Each has length at least two
by the assumption on loops.

We construct an auxiliary multigraph whose vertices are
these straight cycles. Each group shared by two cycles
defines an edge joining them. The multigraph has no loops
and is connected by the strong connectivity of the chosen
component. If two cycles share at least two groups, follow
the first cycle from one shared group to the next and
the second cycle back to the starting group. The first
path contains no other shared group. Their concatenation
is a simple directed cycle with a turn at each shared
endpoint.

Suppose that the auxiliary graph has no parallel edges
but contains a cycle. Choose a shortest such cycle.
On each constituent directed cycle, follow the directed
path from the group shared with its predecessor to the
group shared with its successor. These paths meet only
at the prescribed endpoints. Any additional intersection
would give either a parallel edge or a chord of the
shortest auxiliary cycle. Concatenating the paths gives
a simple directed cycle with a turn at each change of
constituent cycle.

In the remaining case, the auxiliary graph is a tree.
Each group with two active ends belongs to two distinct
straight cycles and defines an edge of the tree.
A leaf of the tree, or its sole vertex, corresponds to
a straight cycle with at most one such group. We call
this cycle a \emph{leaf cycle} and its unique group with
two active ends, if present, the \emph{junction}.
\end{proof}

\section{Total coloring in degree six}\label{sec:totalcolordegsix}

The Total Coloring Conjecture is known to hold for graphs
of maximum degree at most five~\cite{Ros,Vij,K4,K5}.
To complete the proof of Theorem~\ref{thm:sixtotaleight}, it remains
to show that every graph of maximum degree six admits a
proper total coloring with eight colors.

We first establish a clique extension lemma and derive
a bound on the clique number of a vertex-minimal
counterexample to the Total Coloring Conjecture.
In particular, a minimum counterexample to
Theorem~\ref{thm:sixtotaleight} contains no clique of order six.
This allows vertices of a minimum deletion set $X$ to
be exchanged with vertices of certain cliques outside
$X$. By reserving neighbors in $W$ before these
exchanges, we ensure that the vertices of $X$ with two
neighbors in $X\cup W$ form an independent set and that
the required receivers in $W$ are pairwise distinct.

\subsection{Restoring a clique}\label{subsec:restorclique}

We generalize the clique extension lemma of Wu and
Peng~\cite[Lemma~6.1]{WP} from cliques of order six to
cliques of arbitrary order at least three. The proof adapts the parallel classes in Schauz's
construction~\cite[Theorem~2.7]{Schauz}. The vertices
of the clique are ordered according to the colors of
their exterior edges, taking into account the colors
of their neighbors outside the clique.

\Needspace{4\baselineskip}
\begin{lemma}\label{lem:cliqueextension}
Let $D\ge3$ be an integer, and let $C$ be a clique of order
$D$ in a graph $G$ with $\Delta(G)\le D$. Every proper total
coloring of $G-C$ with colors from a set of $D+2$ colors
extends to a proper total coloring of $G$ using the same
set of colors.
\end{lemma}
\begin{proof}
Each vertex of $C$ has at most one neighbor outside $C$.
At a vertex outside $C$ with $d$ neighbors in $C$, the
vertex and its already colored incident edges use at most
$1+D-d$ colors. At least $d+1$ colors are available for the
$d$ edges to $C$. Assign distinct available colors to these
edges, leaving at least one spare color at the outside vertex.
These choices can be made independently at different outside
vertices. For each vertex of $C$ with no outside neighbor,
add a new neighbor of degree one and give this neighbor and
its incident edge distinct colors. For $v\in C$, let $p(v)$
be the color of its exterior edge and $b(v)$ the color of
its outside neighbor. In particular, $p(v)\ne b(v)$.

\stephead{Ordering the parts.}
Partition $C$ according to $p$ and identify each part with
its color. Draw an arc $P\to Q$ between parts if $b(v)=Q$
for every $v\in P$. This digraph has no loops and has maximum
outdegree at most one. We seek a linear order of the parts
in which $Q$ never immediately follows $P$ when $P\to Q$
is an arc.

For a single part there is nothing to prove. For two parts
an appropriate order exists unless both arcs occur. In that
case, recolor one exterior edge at a vertex of $P$ with a
spare color at its outside endpoint. This color differs
from both $P$ and $Q$, the former edge color and the color
of the outside endpoint, respectively. Recompute the parts
and arcs. If the original part $P$ is now empty, all vertices
of $Q$ still have outside neighbors of color $P$, which is
no longer a part color. Placing $Q$ first gives the required
order. Otherwise there are now three parts.

Suppose that there are $s\ge3$ parts and $m$ arcs. For a
permutation $\pi$ of the parts, let $v(\pi)$ count the
forbidden consecutive pairs in $\pi$. Each arc $P\to Q$
contributes to exactly $(s-1)!$ permutations, as the ordered
pair $PQ$ can be treated as a single block. Thus
\[
    \sum_{\pi}v(\pi)=m(s-1)!\le s!.
\]
If $m<s$, some permutation satisfies $v(\pi)=0$. If $m=s$,
every part has outdegree one and the digraph contains a
directed cycle. On a cycle of length at least three, two
successive arcs can occur together in a permutation.
For a cycle $P\rightleftarrows Q$ of length two, consider
the arc from a third part. If its head is $P$ or $Q$, follow
it by the cycle arc leaving that head. Otherwise, choose
either cycle arc. The two chosen arcs occur together as a
block of three parts or as two disjoint blocks. In each case
some permutation satisfies $v(\pi)\ge2$. Since the average
of $v(\pi)$ is one, another permutation satisfies $v(\pi)=0$.

\stephead{Coloring the clique.}
Let $a_1,\ldots,a_s$ be the part colors in the chosen order,
and let $n=D+1$. Index the vertices of $C$ consecutively
from $2$ to $n$ in this order. For each $j<s$, choose as
the last vertex $m_j$ of part $j$ a vertex satisfying
$b(m_j)\ne a_{j+1}$. Such a vertex exists because there
is no arc $a_j\to a_{j+1}$.

Add a vertex indexed by $1$ to form an auxiliary $K_n$.
For each residue $h$ modulo $n$, let $E_h$ consist of the
edges whose endpoint indices sum to $h$ modulo $n$. Each
$E_h$ is a matching, since either endpoint determines the
other. No edge of $E_{1+m_j}$ crosses the cut between
$\{1,\ldots,m_j\}$ and $\{m_j+1,\ldots,n\}$. The sum of
the indices of a crossing edge lies between $m_j+2$ and
$m_j+n$, excluding the residue $1+m_j$.

In $E_{1+m_j}$, assign color $a_{j+1}$ to the edges on
the left of the cut and $a_j$ to those on the right.
The $s-1$ classes used in this way are distinct. The edges
of color $a_j$ form a matching strictly before part $j$
and a matching strictly after it, either of which may be
empty. These matchings have disjoint vertex sets. The
partial edge coloring is proper and avoids $p(v)$ at
each $v\in C$. In particular, the edge $1m_j$ receives
color $a_{j+1}\ne b(m_j)$.

There are $q=n-(s-1)=D+2-s$ remaining classes and $q$
colors outside the set of part colors. The class $E_2$
is among them and contains no edge incident with vertex
$1$, since its partner would have to be $1$ itself.
Each other remaining class contains exactly one edge
$1v$ and must avoid at most one of the available colors,
namely $b(v)$. Of the $q!$ bijections from the remaining
classes to the available colors, at most
$(q-1)(q-1)!<q!$ violate a restriction. Choose a bijection
that respects all restrictions and color each remaining
class with its assigned color.

Retain the colors of the edges inside $C$ and transfer
the color of $1v$ to $v$ for each $v\in C$. Properness
at $1$ makes the vertex colors distinct, and properness
at $v$ separates its color from those of its incident
edges inside $C$. All colors used at $v$ in the auxiliary
graph avoid $p(v)$, and the color on $1v$ also avoids
$b(v)$. Removing the auxiliary vertices and edges gives
the required extension.
\end{proof}

A counterexample to the Total Coloring Conjecture is \emph{vertex-minimal} if every proper induced subgraph
satisfies the conjecture.

\Needspace{4\baselineskip}
\begin{corollary}\label{corly:clique-free}
Every vertex-minimal counterexample $G$ to the Total
Coloring Conjecture satisfies
\( \omega(G)\le\Delta(G)-1.\)
\end{corollary}
\begin{proof}
Let $D=\Delta(G)$. Since the Total Coloring Conjecture
holds for graphs of maximum degree at most five,
we have $D\ge6$. Suppose that $G$ contains a clique
$C$ of order $D$. By the minimality of $G$, the graph
$G-C$ admits a proper total coloring with at most
$D+2$ colors. Lemma~\ref{lem:cliqueextension} extends this coloring
to a proper total coloring of $G$ with at most $D+2$
colors, a contradiction.
\end{proof}

\subsection{Separating the vertices of largest internal degree}\label{subsec:separatvertices}

For $D\subseteq V(G)$, let $e(D)=|E(G[D])|$. A second
minimization identifies cliques in which a vertex exchange
preserves both minima. The prescribed edge set $M$ specifies
the edges along which vertices of $X$ may later borrow from
vertices of $W$.

\Needspace{4\baselineskip}
\begin{lemma}\label{lem:sepinternaldeg}
Let $k\ge3$ and $1\le t<k$ be integers. Suppose that
$\Delta(G)\le k+t$ and that $G$ contains no $K_{k+2}$.
Let $W\subseteq V(G)$ and $M\subseteq E(G)$, with at most
$k$ edges of $M$ incident with each vertex of $W$. For
$X\subseteq V(G)\setminus W$, let $A=V(G)\setminus(X\cup W)$.
Among the sets $X$ for which $G[A]$ is $k$-colorable,
minimize $|X|$ and, subject to this, $e(X\cup W)$. Some
minimizer satisfies both of the following properties.
\begin{enumerate}
\item Each $x\in X$ has at most $t$ neighbors in $X\cup W$.
The vertices of $X$ attaining equality form an independent set.
\item For those vertices $x$ attaining equality that have an
edge of $M$ to $W$, there are pairwise distinct representatives
$w(x)\in W$ such that $xw(x)\in M$.
\end{enumerate}
\end{lemma}
\begin{proof}
In every proper $k$-coloring of $G[A]$, each $x\in X$ has
neighbors of all $k$ colors in $A$. Otherwise a missing
color would allow $x$ to be restored to $A$, contradicting
the minimality of $|X|$. In particular,
\[
    |N_G(x)\cap(X\cup W)|\le\Delta(G)-k\le t.
\]
A vertex of $X$ with exactly $t$ neighbors in $X\cup W$
is called an \emph{equality vertex}.

\stephead{The clique of an equality vertex.}
Fix an equality vertex $x$, and let
$B=(X\setminus\{x\})\cup W$ and $J=G-B$. By the minimality
of $|X|$, the graph $J$ is not $k$-colorable. A vertex $v$
of $J$ is \emph{movable} if $J-v$ is $k$-colorable. In
particular, $x$ is movable.

For any movable vertex $v$, replacing $x$ by $v$ in $X$
preserves $|X|$ and changes $e(X\cup W)$ by
$|N_G(v)\cap B|-t$. The second minimum gives
$|N_G(v)\cap B|\ge t$ and hence $d_J(v)\le k$.
Every proper $k$-coloring of $J-v$ uses all $k$ colors
on the neighbors of $v$ in $J$, since otherwise it extends
to $J$. Thus $d_J(v)=k$, these neighbors have distinct
colors, and $|N_G(v)\cap B|=t$. For any such neighbor $u$,
retain the coloring of $J-v$ away from $u$ and assign the
former color of $u$ to $v$. This gives a proper $k$-coloring
of $J-u$, proving that $u$ is movable.
It follows that the component $C$ of $J$ containing $x$
is $k$-regular and consists entirely of movable vertices.
Every other component is $k$-colorable, since $J-x$ is
$k$-colorable. Thus $C$ is not $k$-colorable, and Brooks'
theorem~\cite{Brooks} gives $C\cong K_{k+1}$ because $k\ge3$.
Exchanging $x$ with any $v\in C$ preserves both minima.
The only change to the components of $G[A]$ is the
replacement of $C-x$ by $C-v$.

\stephead{The effect on the other deleted vertices.}
We claim that each $y\in X\setminus\{x\}$ has at most $t$
neighbors in $C$. Otherwise $y$ has at most $k-1$ neighbors
in $A\setminus C$. Fix a proper $k$-coloring of $G[A\setminus C]$
and choose a color missing on these neighbors. Since $G$
contains no $K_{k+2}$, some $z\in C$ is nonadjacent to $y$.
Choose $v\in C\setminus\{z\}$ as the new deleted vertex
in $C$. Assign the chosen color to $z$ and distribute the
other $k-1$ colors bijectively over $C-\{v,z\}$. There
are no edges from $C$ to $A\setminus C$. Assigning the
color of $z$ to $y$ now gives a valid deletion set
$(X\setminus\{x,y\})\cup\{v\}$ of size $|X|-1$, a
contradiction.

\stephead{Reservations before the exchanges.}
Let $X_0$ be an initial minimizer and let
$A_0=V(G)\setminus(W\cup X_0)$. Consider the components
$Q$ of $G[A_0]$ isomorphic to $K_k$ in which every vertex
has an edge of $M$ to $W$. Any $h$ such components send
at least $kh$ edges of $M$ to $W$, at most $k$ of which
can end at any one vertex. By Hall's theorem~\cite{Hall},
these components admit distinct representatives $w_Q\in W$.
For each $Q$, reserve $w_Q$ and choose $v_Q\in Q$ with
$v_Qw_Q\in M$.

Initially no vertex of $X_0$ is fixed. Whenever the current
set $X$ contains an unfixed equality vertex $x$, exchange
$x$ with a vertex of the component $Q=C-x$ of $G[A]$ and
permanently fix the new member of $X$. If $Q$ has a
reservation, use $v_Q$. Otherwise choose a vertex of $Q$
with no edge of $M$ to $W$.

To justify these choices, we show inductively that each
exchange uses a different, unchanged component of $G[A_0]$.
This holds for the first exchange. The current unfixed
vertex $x$ was present in $X$ at every earlier exchange,
since all newly inserted vertices are fixed. If $Q$ had
been changed earlier, $x$ would be adjacent to all $k$
vertices of the component produced by that exchange.
These vertices lie in the clique of order $k+1$ used
at that step, contradicting the bound of $t<k$ neighbors
in that clique for every other vertex then in $X$.
Each exchange changes only its own component, completing
the induction.

Each exchange preserves both minima and reduces the
number of unfixed vertices by one. The fixed vertices
belong to distinct components of $G[A_0]$ and are
pairwise nonadjacent. Although a fixed vertex may
cease to be an equality vertex after a subsequent
exchange, every equality vertex is fixed at termination.
Thus the equality vertices form an independent set,
and those requiring representatives have pairwise
distinct reservations in $W$.
\end{proof}

\subsection{Requests in a six-regular graph}\label{subsec:requestdgsixr}

Suppose that Theorem~\ref{thm:sixtotaleight} fails, and choose a
counterexample $G_0$ of minimum order. Since the Total
Coloring Conjecture holds for graphs of maximum degree
at most five, we have $\Delta(G_0)=6$. By
Corollary~\ref{corly:clique-free}, $G_0$ is $K_6$-free.

We reduce the problem to a six-regular graph while
preserving the exclusion of $K_6$. Starting with $G_0$,
construct $G_{i+1}$ from $G_i$ whenever $G_i$ is not
six-regular. Take two vertex-disjoint copies of $G_i$
and, for each vertex $v\in V(G_i)$ with $d_{G_i}(v)<6$,
add an edge between its two copies. The resulting graph
$G_{i+1}$ is simple and contains each copy of $G_i$
as an induced subgraph. Each vertex of degree less than
six gains one incident edge, while vertices of degree
six retain their degree.
The added edges form a matching, so no triangle meets
both copies. In particular, every clique of order six
is contained in one copy. After at most six iterations,
we obtain a six-regular $K_6$-free graph $G$ containing
$G_0$ as an induced subgraph. It suffices to find a
proper total coloring of $G$ with eight colors, since
its restriction to $G_0$ is also a proper total coloring.

Apply Theorem~\ref{thm:sixfourpack} and adopt the notation
$M,W,H,\psi,\lambda$ of Section~\ref{sec:transfercolor}. Each vertex
of $W$ has degree three in both $M$ and $H$, and every
other vertex has degree four in $M$ and degree two in
$H$. Lemma~\ref{lem:sepinternaldeg} applies with $k=4$ and $t=2$.
Choose a minimum deletion set $X$ as in that lemma, retain
the reservations $w(x)$, and fix a proper vertex coloring
$\varphi$ of $G[A]$ with colors from $S$.

A vertex $x\in X$ is \emph{tight} if it has two neighbors
in $X\cup W$. The tight vertices form an independent set.
Since $\Delta(G[X])\le2$ and every vertex of degree two
in $G[X]$ is tight, each component of $G[X]$ is an isolated
vertex, a single edge or a path of order three. On such
a path only the middle vertex is tight, and no vertex of
the path has a neighbor in $W$.
By Lemma~\ref{lem:famreqnotw}, each $x\in X$ has a neighbor of
every label in $A$. At a tight vertex each label occurs
exactly once among its four neighbors in $A$. At a vertex
with exactly one neighbor in $X\cup W$, precisely one label
occurs twice among its five neighbors in $A$.

All label requests are specified before representatives
are chosen. Within each component of $G[X]$, the vertices
requesting any given label will form an independent set.
Since distinct components have no edges between them,
Lemma~\ref{lem:famreqnotw} then gives pairwise distinct representatives
in $A$ for all requests simultaneously. Representatives in
$W$ are taken only from the reservations in Lemma~\ref{lem:sepinternaldeg}.

The following special case of Lemma~\ref{lem:famreqnotw} will
also be useful. For distinct nonadjacent vertices $x,y\in X$,
\begin{equation}\label{eq:comneigh6.1}
    |(N_G(x)\cup N_G(y))\cap A_i|\ge2
    \qquad (i\in S).
\end{equation}
In particular, a common neighbor in $A$ cannot be the
unique neighbor of its label at both $x$ and $y$.

Consider a component $xy$ of $G[X]$ with $xy\in H$ and
neither endpoint tight. Let $ux,xy,yv$ be the successive
edges of $H$ through this pair, where $u,v\in A$. The
two ends each request two labels, partitioning $S$. If
$\varphi(u)\ne\varphi(v)$, let $x$ request $\varphi(v)$
and $y$ request $\varphi(u)$, and assign one of the two
remaining labels to each end as its second request.
Neither end can then have its own position as a representative.

For equal labels, fix a single fixed-point-free involution
$f$ of $S$ for the entire construction. The following
asymmetric choice of requests, related to Wu and
Peng~\cite[Lemma~5.1]{WP}, will be used to close a cycle.

\Needspace{4\baselineskip}
\begin{lemma}\label{lem:requetwolab}
Suppose that $\varphi(u)=\varphi(v)=i$. The ends can be
named $x,y$ and a label $j\ne i$ chosen such that $y$
requests $i,j$ and $x$ requests the other two labels, with
the following property for every assignment of representatives.

Suppose that $v$ represents the request by $y$ for $i$
and that the edge from $y$ to its other representative
has special color $\beta$. If an edge from $x$ to one of
its representatives also has color $\beta$, let $a$ be
the other representative of $x$. Then $a$ is the unique
neighbor of its label at $x$, and at least one of the
following holds.
\begin{enumerate}
\item The unique neighbor of label $i$ at $x$ is $u$.
\item The label of $a$ is $f(i)$.
\end{enumerate}
\end{lemma}
\begin{proof}
If label $i$ occurs only once at either end, name that
end $x$ and let $j$ be its repeated label. The label $i$
and both labels requested by $x$ occur only once at $x$,
giving the required uniqueness and conclusion~(1).

Suppose that $i$ occurs twice at each end. At each end,
one occurrence is on the exterior edge of $H$. The four
edges of $M$ at that end therefore lead to vertices of
four distinct labels in $A$. For $b\in S$, let $\pi(b)$
be the label reached from $x$ by the special color that
leads from $y$ to label $b$. This defines a permutation
of $S$. If $\pi(j)\in\{i,j\}$ for some $j\ne i$, choose
this $j$. The coincidence of special colors in the statement
is then impossible, since $x$ requests neither $i$ nor $j$.

Otherwise, $\pi$ restricts to a fixed-point-free permutation
of $S\setminus\{i\}$ and is a three-cycle on this set.
Choose $j=\pi(f(i))$. If the coincidence occurs, the edge
of color $\beta$ at $x$ leads to label $\pi(j)$. The three
distinct labels $f(i),j,\pi(j)$ exhaust $S\setminus\{i\}$.
The other representative $a$ of $x$ has label $f(i)$ and
is the unique neighbor of that label at $x$, proving~(2).
\end{proof}

\subsection{Scheduling and the equality case}
\label{subsec:schedequal}

We now describe the requests and the scheduling rules
for each type of component. All requests depend only
on the initial coloring and the reservations. The
simultaneous assignment of representatives in
Section~\ref{subsec:requestdgsixr} is made for
\emph{all} components before scheduling begins.

An \emph{option} is a retained representative.
The only options added from $W$ are the pairwise
distinct reserved representatives. An option $a$
of a requester $x$ may be joined to $x$ by an edge
of either $M$ or $H$, but only an edge of $M$ can
be used for a transfer. If $xa\in M$, we call
$\psi(xa)$ the \emph{color of the option},
regardless of whether $a$ is ready or blocked.

Initially $U=X$. As in Section~\ref{subsec:labelrequest},
an option is blocked if it belongs to $N_H(U)$ and
ready otherwise. For an unscheduled requester $x$,
every option $a$ with $xa\in H$ is necessarily
blocked. In particular, every ready option of $x$
is joined to $x$ by an edge of $M$.

Each blocked option occupies at least one position,
namely the outside endpoint of an edge of $H$ from
$U$ to $A\cup W$. Distinct representatives occupy
distinct positions. Thus the number of blocked options
is at most the number of positions.

\stephead{The two-option rule and deferred choices.}
In the cases specified below, a vertex with exactly
one unscheduled neighbor in $X$ may be scheduled
whenever it has two ready options. We call this the
\emph{two-option rule}. Whenever this rule is applied,
we reserve two ready options and remove the vertex
from $U$ without choosing between them. The two
options have distinct special colors, since their
corresponding edges meet at the requester.

Both options are retained until the special color
of the remaining neighbor has been determined.
They remain ready as $U$ decreases, and neither
representative can be used by another requester.
In particular, the deferred choice imposes no
restriction on the special color of the remaining
neighbor. Each deferred choice depends only on the special
color of a vertex scheduled later. These dependencies
are therefore acyclic. Before executing any transfer,
we resolve all deferred choices in reverse scheduling
order. When a deferred choice is resolved, the special
color of the remaining neighbor is already determined,
and at least one of the two reserved options avoids
that color.

The last unscheduled vertex of a component may use
any ready option remaining after the prescribed
exclusions. Conflicts with neighbors whose special
colors have already been determined are prevented
by these exclusions. Any previously scheduled neighbor
whose choice has been deferred will avoid the color
of the last vertex when its own choice is resolved.
If the last two unscheduled vertices of a component
are joined by an edge of $H$, they may also be
scheduled together whenever they have ready options
of distinct special colors. Their transfers are then
executed successively as individual transfers in
either prescribed order.

Scheduling several vertices together means that
they are removed from $U$ in a single scheduling
step. An individual transfer followed immediately
by an internal transfer also constitutes a single
scheduling step. Except in a batch, the transfers
scheduled in the same step are executed successively
in the prescribed order. The stopping condition is
tested only after an entire scheduling step has
been completed.

\stephead{Components without a tight vertex.}
An isolated vertex requests all four labels. If it has
a neighbor $w\in W$, discard any option joined to it by
an edge of special color $\lambda(w)$. At most one option
is lost because $\psi$ is proper. Schedule the vertex
as soon as an option is ready.
For a component $xy$ with $xy\in M$, designate one end
to request all four labels. When an option is ready, the
requester borrows externally and its mate immediately
borrows along $xy$. The two special colors differ because
their edges meet at the requester. For $xy\in H$, use
the two requests at each end specified in
Section~\ref{subsec:requestdgsixr}. Either end with two ready options
may be scheduled first.

\stephead{A tight vertex $x$ with a neighbor $y\in X$ along $xy\in M$.}
Let $\beta=\psi(xy)$. If the other neighbor of $x$ in
$X\cup W$ is $w\in W$, designate $y$ as the requester
when $\beta\ne\lambda(w)$ and $x$ otherwise. The designated end
requests all four labels and the preceding rule for
internal borrowing applies. In the first case $x$ receives
$\beta$. In the second, $x$ borrows externally along an
edge whose color differs from $\beta=\lambda(w)$. In
both cases the color at $x$ differs from those at $w$
and $y$.

If the other neighbor is $z\in X$, both leaves $y,z$
request all four labels. When $xz\in M$, either leaf
with a ready option may borrow first. Immediately
afterwards, $x$ borrows along the edge to that leaf.
At the remaining leaf, discard any option of the color
just assigned to $x$.
When $xz\in H$, discard any option of color $\beta$ at
$z$ from the outset and schedule $z$ as soon as an option
is ready. Independently, as soon as $y$ has a ready
option, schedule $y$ followed immediately by $x$ borrowing
along $xy$. In every case of internal borrowing, both
$H$-neighbors of the external borrower lie outside $X$,
as required in Section~\ref{subsec:simindivtransf}.

\stephead{A tight vertex $x$ adjacent to $W$ with no edge of $M$ to $X$.}
If $x$ is isolated in $G[X]$, it requests all four labels.
Discard the options whose special colors occur on its two
neighbors in $W$. If two options are discarded and $x$
has an edge of $M$ to $W$, add the reserved representative
$w(x)$. Both forbidden colors occur on the discarded
edges at $x$, and the color of $xw(x)$ differs from both.
Schedule $x$ as soon as an option is ready.

Otherwise, $x$ has a neighbor $y\in X$ with $xy\in H$
and a neighbor $w\in W$. If an edge of $M$ from $x$ to
$A$ has color $\lambda(w)$, exclude the label of its
endpoint in $A$ from the two requests at $x$. This
excludes at most one label and prevents a color conflict
with $w$, since each label occurs exactly once at $x$.
Let $y$ request the complementary two labels. If $xw\in M$,
add $w=w(x)$ as a third option at $x$. The color of $xw$
differs from $\lambda(w)$ by the initial coloring. Either
end with two ready options may be scheduled first, or
both ends may be scheduled together as above.

\stephead{A path $y,x,z$ with $yx,xz\in H$.}
Each leaf has one exterior $H$-neighbor in $A$. Let $x$
request the labels of the two positions, choosing an
arbitrary second distinct label if they coincide. Both
leaves request the complementary two labels. The leaves
are nonadjacent, and neither can have its own position
as a representative.

A leaf with two ready options may be scheduled first.
If both leaves precede the center, their choices can
be resolved independently once the color of the center
is known. After one leaf has been scheduled, either
remaining vertex with two ready options may be
scheduled next. The rules for the last pair and the
last vertex also apply.

The three vertices may be scheduled together if each
has a ready option and the options can be chosen so
that the center receives a special color different
from those of both leaves. In this case, the three
transfers are executed successively as individual
transfers in any prescribed order. All three receivers
are ready before the first transfer and remain ready
as $U$ decreases.

In each case, the vertices requesting a given label
in a component form an independent set, as required
for the simultaneous assignment. All exclusions
involving $W$ precede the use of an option. Whenever
a choice is deferred, the corresponding vertex has
exactly one unscheduled neighbor in $X$ and retains
two ready options of distinct special colors.

\stephead{Counting at a stop.}
Suppose that $U\ne\varnothing$ and none of the scheduling
rules applies. For each component $K$ of $G[X]$, let
$R=V(K)\cap U$, and consider only nonempty sets $R$.
Let $b(R)$ denote the number of blocked options at
vertices of $R$, with blockage determined by the entire
set $U$, and let $p(R)$ denote the number of positions
defined by edges of $H$ joining $R$ to $A\cup W$.

A blocked option at a vertex of $R$ may occupy a
position defined by an edge from a different component
of $G[X]$. The upper bound on the number of blocked
options therefore applies globally, whereas the lower
bounds in the tables below are obtained separately
for each $R$. 

Since $d_H(x)=2$ for every $x\in X$, we have
\[
    p(R)=\sum_{x\in R}\bigl(2-d_{H[X]}(x)\bigr).
\]
An edge to a previously scheduled vertex of $X$
contributes no position. At a vertex where one ready option permits a move,
all retained options are blocked. Where the two-option
rule applies, at most one option is ready. No additional
option is excluded because of a deferred choice at a
previously scheduled neighbor.

The first table covers components of order at most two.
For a pair with a tight end, let $x$ be that end and $w$
its neighbor in $W$. A pair is intact if both ends are
unscheduled and split if only one is unscheduled.

\begin{center}
\small\setlength{\tabcolsep}{3pt}\renewcommand{\arraystretch}{1.18}
\begin{tabularx}{\linewidth}{@{}>{\raggedright\arraybackslash}Xcc@{}}
\toprule
\textbf{Component and state} & \shortstack{\textbf{Lower bound}\\\textbf{on $b(R)$}} & \textbf{$p(R)$} \\
\midrule
Isolated, nontight & $4-1=3$ & $2$ \\
Isolated, tight, with an $M$-edge to $W$ & $\min(4-1,4-2+1)=3$ & $2$ \\
Isolated, tight, both edges to $W$ in $H$ & $4-2=2$ & $2$ in $W$ \\
Pair in $M$, intact, with or without a tight end & $4$ & $2+2=4$ \\
Pair in $H$, intact, neither end tight & $(2-1)+(2-1)=2$ & $1+1=2$ \\
Pair in $H$, intact, $xw\in M$ & $(3-1)+(2-1)=3$ & $1+1=2$ \\
Pair in $H$, intact, $xw\in H$ & $(2-1)+(2-1)=2$ & $1+1=2$, one in $W$ \\
Pair in $H$, split & $2$ & $1$ \\
\bottomrule
\end{tabularx}
\end{center}

For a split pair in $H$, the first endpoint was
scheduled by the two-option rule, and its final
choice remains deferred. The remaining endpoint
therefore retains at least two options, since no
option is excluded by the deferred choice.
A single ready option would permit a move. At a
stop, all its retained options must be blocked,
giving $b(R)\ge2>1=p(R)$.

\Needspace{13\baselineskip}
For a component of order three, let $x$ be the center and
$y,z$ the leaves. In the mixed case, $xy\in M$ and $xz\in H$.

\begin{center}
\small\setlength{\tabcolsep}{4.5pt}\renewcommand{\arraystretch}{1.18}
\begin{tabularx}{\linewidth}{@{}lXcc@{}}
\toprule
\textbf{Internal edges} & \textbf{Vertices in $R$} & \shortstack{\textbf{Lower bound}\\\textbf{on $b(R)$}} &
\textbf{$p(R)$} \\
\midrule
Both in $M$ & All & $4+4=8$ & $2+2+2=6$ \\
Both in $M$ & One leaf & $4-1=3$ & $2$ \\
Mixed & All & $4+(4-1)=7$ & $2+1+1=4$ \\
Mixed & $y,x$ & $4$ & $2+1=3$ \\
Mixed & $z$ & $4-1=3$ & $1$ \\
Both in $H$ & All & $(2-1)+(2-1)+0=2$ & $1+1+0=2$ \\
Both in $H$ & Center and one leaf & $(2-1)+(2-1)=2$ & $0+1=1$ \\
Both in $H$ & One vertex & $2$ & At most $1$ \\
\bottomrule
\end{tabularx}
\end{center}

For a path of order three with at least one internal
edge in $M$, the center is always scheduled immediately
after one of the leaves. Since both transfers belong
to the same scheduling step, a stop cannot occur
between them.

When both internal edges belong to $M$, a single
ready option at either leaf permits a move. All eight
options are therefore blocked while the path is intact.
After the first scheduling step on the path, only the
other leaf remains.

In the mixed case, $y$ and $x$ are always scheduled
consecutively in this order, while $z$ can be scheduled
independently. The only possible nonempty sets $R$ are
$\{x,y,z\}$, $\{x,y\}$, and $\{z\}$. The vertex $y$
retains four options and $z$ at least three.

When both internal edges belong to $H$, each leaf of
an intact path has at most one ready option at a stop.
The center cannot be scheduled first by the two-option
rule, and no blocked option at the center is needed
for the lower bound. The first scheduling step on an
intact path selects either a single leaf or all three
vertices together. In particular, the state $R=\{y,z\}$
cannot occur.

These rules account for all possible nonempty sets
$R$ in the second table.

The tables give $b(R)\ge p(R)$ for every nonempty
set $R$. Summing over these sets yields
\[
    \sum_R p(R)
    \le \sum_R b(R)
    \le |N_H(U)\cap(A\cup W)|
    \le \sum_R p(R).
\]
The second inequality holds because the blocked
options are distinct representatives in
$N_H(U)\cap(A\cup W)$. The last follows from
\[
    \sum_R p(R)
    =\sum_{a\in N_H(U)\cap(A\cup W)}
       |N_H(a)\cap U|,
\]
where each summand is at least one. Equality holds throughout. Since
\( \sum_R\bigl(b(R)-p(R)\bigr)=0\)
and every summand is nonnegative, each nonempty
set $R$ satisfies $b(R)=p(R)$ and attains the
lower bound in its row of the corresponding table.
All rows for partially scheduled components give
strict inequalities. Thus every component meeting
$U$ is intact.

Equality in the last inequality gives
$|N_H(a)\cap U|=1$ for every
$a\in N_H(U)\cap(A\cup W)$. In particular, all
positions occur at distinct vertices. Equality in
the second inequality implies that each of these
vertices is a blocked representative. Thus the
blocked options and the positions are in one-to-one
correspondence.

Every row in which a representative in $W$ was
added also gives $b(R)>p(R)$. All options at
vertices of $U$ therefore lie in $A$. Since every
position is occupied by a blocked representative,
no position lies in $W$. This rules out both an
isolated tight vertex with two edges of $H$ to $W$
and a pair in $H$ with $xw\in H$.

\subsection{From a stop to a directed cycle}\label{subsec:directedcy}

The equality conditions leave precisely the following
types of groups.
\begin{itemize}
\item In a \emph{matching pair}, all four representatives
of the requester are blocked. Any edge to $W$ belongs
to $M$, and the choice of requester already accounts
for the color at its endpoint in $W$.

\item Neither end of a \emph{path pair} is tight. Each
end has one blocked option and one ready option. The two
ready options have the same color, since otherwise the
pair could be scheduled together.

\item A \emph{triple} has both internal edges in $H$.
Each leaf has one blocked option and one ready option,
and both options at the center are ready. The colors of
the ready options at the leaves are distinct and form
exactly the set of colors available at the center.
Otherwise the center could avoid both leaf colors and
the entire path could be scheduled at once.
\end{itemize}

For each blocked representative, draw an arc from the
requesting group to the group containing the vertex of
$U$ that defines the occupied position. Record the sending
and receiving ends of each arc. At a matching pair, retain
only those incoming arcs that enter the two positions of
the mate of the requester. At a path pair or a triple,
delete any arc from an end to its own position and call
that end \emph{inactive}. All other ends of such groups
are \emph{active}. The ends of a triple are its leaves.

At most one end of a path pair is inactive. If the position
labels differ, neither end requests its own position label.
If they coincide, only one end requests the common label.
Neither leaf of a triple requests its own position label.

Every retained arc corresponds to an edge of $M$. An edge
of $H$ from a requester to its representative would make
that representative the requester's own position, since
all position vertices are distinct. All such arcs have
been deleted, including those entering the positions of
the requester in a matching pair. Loops between distinct
ends of a group are retained. Each such loop either passes
through a matching pair or is a turn.

These deletions affect only the auxiliary digraph
used to find a directed cycle. All options of vertices
that remain unscheduled after the batch are retained
when the scheduling procedure resumes.

Initially each position receives exactly one arc. Neither
type of deletion removes an arc entering an active end or
a position of the mate in a matching pair. Each matching
pair thus has indegree two. Each active end of a path pair
or a triple receives one arc and sends at most one, since
it has only one blocked option. An inactive end receives
no arc and its only outgoing arc has been deleted.
Lemma~\ref{lem:activerecesend} now gives a directed cycle through a
matching pair, a cycle with a turn, or a straight leaf
cycle of length at least two with at most one junction.

We schedule the groups on the chosen cycle as a batch.
In a matching pair, the requester uses the representative
on its outgoing arc and its mate borrows internally.
In a path pair, the sending end uses the blocked
representative on its outgoing arc and the other end
uses its ready representative. The ready options had the
same color, whereas the two options at the sending end
have distinct special colors. The resulting vertex colors differ.

In a triple with sending leaf $y$, let $z$ use its ready
option. At the center $x$, choose the representative whose
edge has the color of the ready option at $y$. This color
differs from the ready color at $z$ and from the special
color of the arc edge at $y$. The leaves need not receive
distinct colors. Interchange $y$ and $z$ if $z$ sends
the arc.

These choices respect all adjacencies within each group
and all edges to $W$. The groups are intact components
of $G[X]$, with no edges of $G[X]$ to previously
scheduled vertices or to other groups. Remove the chosen
groups from $U$ and resume the procedure of
Section~\ref{subsec:schedequal}. Each move or batch
strictly decreases $|U|$. Once all vertices have been
scheduled, resolve the deferred choices in reverse
scheduling order.

We now verify conditions~(a)--(e) of
Lemma~\ref{lem:executschedule}. Each vertex of $X$
is assigned exactly one transfer. The external receivers
are pairwise distinct by the simultaneous assignment
of representatives in $A$ and the reservations in $W$.
Every individual transfer uses a ready external receiver,
and every immediate internal transfer satisfies the
prescribed neighborhood and ordering conditions.

At the start of each batch, every component of $G[X]$
meeting $U$ is intact. The vertex sets of these
components partition $U$ into groups of the prescribed
types. Moreover, $N_H(U)\setminus U\subseteq A$, and
all positions occur at distinct vertices. Every
selected arc corresponds to an edge of $M$, and all
other external receivers used by the batch are ready.
Internal borrowing within each matching pair on the
selected cycle is performed simultaneously with the
other transfers in the batch.

The choices described above, together with the
resolution of the deferred choices, yield a proper
vertex coloring of $G[X\cup W]$ with the special
colors. It remains only to verify that every batch
cycle closes for the lists obtained during execution.

\subsection{Closing the leaf cycle}\label{subsec:closeleafcy}

\begin{proof}[Completion of the proof of Theorem~\ref{thm:sixtotaleight}]
Consider a batch at the time of its execution.
After the preliminary coloring described in
Section~\ref{subsec:simindivtransf}, each matching
pair has two segments of length two, each path pair
has a segment of length three, and each triple has
a segment of length four. In a triple, the sending leaf
determines the ready receiver used by the center. The
ordinary color forbidden at the center is known before
the input arrives.

By Lemma~\ref{lem:inputadmout}, every cycle through a matching
pair or with a turn closes. This includes every retained
loop. A straight leaf cycle has at most one junction.
Since every triple has two active ends, each nonjunction
is a path pair. In particular, a straight leaf cycle of
length two contains a path pair and closes by the same lemma.

\stephead{Labels at the nonjunctions.}
Consider a straight leaf cycle of length at least three.
Each nonjunction $P$ is a path pair with one inactive end.
Its two positions have the same label $i_P$, since distinct
labels would prevent either end from requesting its own
position label. In the notation of Lemma~\ref{lem:requetwolab},
only $y$ requests $i_P$. Thus $y$ is inactive and its
blocked representative is $v$. The two ready options have
the same special color $\beta$ by the stopping condition.
The active end $x$ sends its arc to its other representative
$a$, which is the unique neighbor of its label at $x$ by
Lemma~\ref{lem:requetwolab}.

Suppose that the successor $Q$ of $P$ is also a nonjunction.
The target of the arc is the active position of $Q$.
The active ends of $P$ and $Q$ lie in distinct components
of $G[X]$ and are nonadjacent. By~\eqref{eq:comneigh6.1}, the
target cannot be the unique neighbor of its label at both
ends. Since it is unique at the sending end of $P$,
conclusion~(1) of Lemma~\ref{lem:requetwolab} fails at $Q$.
By conclusion~(2), the arc leaving $Q$ reaches a position
of label $f(i_Q)$.

If there is no junction, this applies at every group.
The labels of successive positions along the cycle are
related by $f$ and belong to a single two-element orbit
of this involution.

\stephead{The possible junction.}
If there is a junction $B$, let the groups in the direction
of the arcs be
\[
    B,P_1,\ldots,P_m,B,\qquad m\ge2,
\]
where $P_1,\ldots,P_m$ are nonjunctions. Let $c$ be the
label of the position receiving the incoming arc at $B$.
The corresponding end of $B$ has five neighbors in $A$,
whether it is an end of a path pair or a leaf of a triple.
The position is the unique neighbor of label $c$ at the
sending end of $P_m$. By~\eqref{eq:comneigh6.1}, the receiving
end of $B$ has at least two neighbors of label $c$ in $A$.
Thus $c$ is the only repeated label at this end of $B$.

For $2\le j\le m$, conclusion~(2) of Lemma~\ref{lem:requetwolab}
holds at $P_j$. Starting with $f(i_{P_m})=c$ and using
$f(i_{P_j})=i_{P_{j+1}}$ for $2\le j<m$ gives
\[
    i_{P_j}\in\{c,f(c)\}\qquad(2\le j\le m).
\]
If conclusion~(2) also holds at $P_1$, then
$f(i_{P_1})=i_{P_2}$, giving the same inclusion for $j=1$.
Otherwise, conclusion~(1) makes the active position of
$P_1$ the unique neighbor of its label at its active end.
Since the passage through $B$ is straight, the end sending
the arc to $P_1$ is the same end that receives the arc
from $P_m$. By~\eqref{eq:comneigh6.1}, the label $i_{P_1}$ occurs
at least twice at that end of $B$. Its only repeated label
is $c$, giving $i_{P_1}=c$.

\stephead{A color fixed around the cycle.}
Let $D$ be the two-element orbit obtained above.
If any step admits a common output for its two inputs,
the cycle closes by Lemma~\ref{lem:inputadmout}.
Otherwise, every step is a bijection. Let $T$ be the
output list of the junction if there is one, and any
output list otherwise. Since $T$ omits the label of
its position and this label belongs to $D$, we have
$T\ne D$. As $|T|=|D|=2$, we may choose a color
$\gamma\in T\setminus D$.

Recall that the input list of each group is the output
list of its successor along the directed cycle.
We therefore propagate $\gamma$ through the groups
in reverse cyclic order.

For each nonjunction $P$, let $I_P$ and $T_P$ denote
its input and output lists, respectively, and let
$g_P\colon I_P\to T_P$ be the corresponding bijection.
By Lemma~\ref{lem:inputadmout}, an input outside $T_P$
can force a unique output only if it is the common
position label of $P$, which belongs to $D$.
Since every input forces a unique output and a straight
passage fixes every input in its output list, we have
\[
    \gamma\in I_P\setminus D
    \quad\Longrightarrow\quad
    \gamma\in T_P\setminus D
    \quad\text{and}\quad
    g_P(\gamma)=\gamma.
\]

If there is no junction, repeated application of this
implication around the cycle returns $\gamma$ to the
initial list. If there is a junction, after passing
through all nonjunctions, $\gamma$ belongs to both
the input and output lists of the junction. The
straight passage at the junction also fixes $\gamma$.
In either case, $\gamma$ is a common fixed point of
all the bijections around the cycle.

Every batch cycle closes. By Lemma~\ref{lem:executschedule}, the
schedule yields a proper total coloring of $G$ with at
most eight colors. The vertices of $W$ retain their missing
matching colors, those of $X$ receive the special colors
freed by their transfers, and those of $A$ retain their
labels. Restricting this coloring to $G_0$ contradicts
the choice of $G_0$ in Section~\ref{subsec:requestdgsixr} and completes
the proof of Theorem~\ref{thm:sixtotaleight}.
\end{proof}

\section{A limitation of the packing approach}\label{sec:packapprolimit}
Increasing the number of matchings in a packing reduces
the number of ordinary colors available for completing
the total coloring. A natural question is whether the
deletion set can still be chosen subject to a uniform
bound on its internal and external adjacencies.

Let $G$ be an $r$-regular graph and let
$(M_1,\ldots,M_p)$ be a maximal packing. Let
\(  W=\bigcup_{i=1}^{p}D(M_i)\) and \(q=r+2-p\). 
For a given nonnegative integer $b$, we ask whether
there exists a set $X\subseteq V(G)\setminus W$ such that
\begin{equation}\label{eq:deletevex7.1}
    \chi(G-W-X)\le q,\qquad
    |N_G(x)\cap(W\cup X)|\le b
    \quad\text{for every }x\in X.
\end{equation}
No minimality assumption is imposed on $X$.

\Needspace{4\baselineskip}
\begin{proposition}\label{prop:compltprocdt}
Let $r\ge13$ be an odd integer, let $t=r-1$, and let
$G=K_t\square K_3$. Then $G$ is $r$-regular and admits
$r-2$ edge-disjoint perfect matchings. For every integer
$b$ with $0\le b\le5$, the largest integer $p$ for which
$G$ admits a maximal packing of $p$ matchings and a set
$X$ satisfying~\eqref{eq:deletevex7.1} is nine.
\end{proposition}
\begin{proof}
\stephead{An upper bound on the number of matchings.}
The graph $G$ consists of three rows, each inducing a
clique of order $t$, and $t$ columns, each inducing a
triangle. Every vertex has degree $(t-1)+2=r$.
Let $(M_1,\ldots,M_p)$ be a maximal packing of $G$,
and suppose that $X$ satisfies~\eqref{eq:deletevex7.1}. Since
each row is a clique, every independent set in $G$
has at most three vertices. For each $i$, the set
$D(M_i)$ is independent and has even cardinality,
as $|V(G)|=3t$ is even. In particular,
\(    |D(M_i)|\le2\) and \(|W|\le2p\). 
By~\eqref{eq:deletevex7.1}, at most $q$ vertices in each row
can lie outside $W\cup X$. It follows that
\[
\begin{aligned}
    |X|\ge3t-|W|-3q\ge3t-2p-3q=p-9.
\end{aligned}
\]

If $p\ge10$, then $X\ne\varnothing$. For any $x\in X$,
the row containing $x$ alone contributes at least
\(
    t-1-q=p-4\ge6
\)
neighbors of $x$ in $W\cup X$, contradicting
\eqref{eq:deletevex7.1} since $b\le5$. Thus $p\le9$.

\stephead{A packing of perfect matchings.}
Index the columns by
$\{\infty\}\cup\mathbb Z_{t-1}$. In each row, for
every $s\in\mathbb Z_{t-1}$, let $F_s$ consist of
the edges joining distinct finite indices whose sum
is $s$ modulo $t-1$, together with the edge joining
$\infty$ to $s/2$.

Since $t-1$ is odd, the involution $i\mapsto s-i$
on $\mathbb Z_{t-1}$ has a unique fixed point $s/2$.
Each $F_s$ is therefore a perfect matching of the row.
Every edge within a row belongs to exactly one such
matching, giving a one-factorization of $K_t$.

For each $s\in\mathbb Z_{t-1}$, the union of the three
corresponding matchings $F_s$, one from each row, is
a perfect matching of $G$. These $t-1=r-2$ perfect
matchings are pairwise edge-disjoint.

\stephead{A maximal packing of nine matchings.}
We construct a maximal packing of nine matchings
satisfying~\eqref{eq:deletevex7.1} with $X=\varnothing$.

Orient the triangle formed by the three row indices
cyclically. For each directed pair of rows $L\to R$
and each $j\in\{0,1,2\}$, construct a matching as
follows:
\begin{enumerate}
\item In row $L$, take $F_{2j+3}$ and delete the edge
joining columns $j$ and $j+3$.
\item In row $R$, take $F_{2j+6}$ and delete the edge
joining columns $j$ and $j+6$.
\item Add the edge joining rows $L$ and $R$ in column $j$.
\item In the third row, take an entire factor with an
index outside $\{3,5,6,7,8,10\}$, using distinct such
indices for the three matchings in which this row is
the third row.
\end{enumerate}

There are three directed pairs of rows and three choices
of $j$, giving nine matchings. Each row occurs once as
a tail and once as a head for each value of $j$. The
six prescribed factor indices in each row are
\[
    3,5,7,\qquad 6,8,10.
\]
These indices are pairwise distinct modulo $t-1$,
since $t-1\ge11$. At least three further distinct
factor indices are therefore available in each row
for the matchings in which it is the third row.
Choose these indices to be distinct from one another
and from the six prescribed indices.
No two matchings use the same factor in any row,
and all edges joining different rows are distinct.
The nine matchings are thus pairwise edge-disjoint.

For the matching associated with $L\to R$ and $j$,
the only unmatched vertices are the vertex in column
$j+3$ of row $L$ and the vertex in column $j+6$ of
row $R$. These vertices lie in distinct rows and
distinct columns and are therefore nonadjacent.
Each of the nine matchings is maximal in $G$.
In each row, the unmatched vertices occupy columns
$3,4,5$ when the row is a tail and columns $6,7,8$
when it is a head. Each of these six vertices is left
unmatched by exactly one matching. This proves
admissibility, and $W$ consists precisely of all
vertices in columns $3,\ldots,8$.

Let $X=\varnothing$. Since $p=9$, we have
\(    q=r+2-p=r-7=t-6\).
Index the remaining $q$ columns by $\mathbb Z_q$
and the three rows by $0,1,2$. Assign to the vertex
in row $i$ and column $j$ the color
\(    i+j\pmod q\).
The colors are distinct within each row and within
each column, since $q\ge6$. This gives a proper
$q$-coloring of $G-W$. The second condition
in~\eqref{eq:deletevex7.1} holds vacuously because
$X=\varnothing$. The upper bound of nine is therefore
attained for every $0\le b\le5$.
\end{proof}

The packing of nine matchings constructed above is not
optimal in total size. Since $G$ admits nine edge-disjoint
perfect matchings, every optimal admissible packing of
nine matchings consists entirely of perfect matchings.
In this case $W=\varnothing$, and the first condition
in~\eqref{eq:deletevex7.1} requires at least six vertices of each
row to belong to $X$. Each vertex of $X$ then has at
least five neighbors in $X$ within its own row.
Consequently, for $b\le4$, no optimal admissible packing
of nine matchings satisfies~\eqref{eq:deletevex7.1} with any
choice of $X$.

\stephead{A direct total coloring.}
The preceding obstruction concerns the choice of the
deletion set $X$. Nevertheless, the graphs in
Proposition~\ref{prop:compltprocdt} admit proper total colorings
with $r+2$ colors. We give a direct construction.
Reindex the columns by the nonzero elements of
$\mathbb Z_r$ and let $\tau$ be the permutation of
$\mathbb Z_r$ defined by $\tau(i)=2i$. Since $r$ is
odd, multiplication by two is invertible in
$\mathbb Z_r$.
For a permutation $\pi$ of $\mathbb Z_r$ fixing zero,
define the following coloring of a row, identifying
each vertex with its column index:
\[
    c(i)=\pi\tau\pi^{-1}(i),\qquad
    c(ij)=\pi\bigl(\pi^{-1}(i)+\pi^{-1}(j)\bigr)
    \quad(i\ne j).
\]
For each fixed $i$, the map
\(    j\longmapsto
    \pi\bigl(\pi^{-1}(i)+\pi^{-1}(j)\bigr)
\)
is a permutation of $\mathbb Z_r$. The value at $j=i$
is the vertex color $c(i)$, and the value at $j=0$
is $i$. Thus the vertex $i$ and its incident edges
within the row use every color in
$\mathbb Z_r\setminus\{i\}$ exactly once. The vertex
colors within the row are pairwise distinct because
$\pi\tau\pi^{-1}$ is a permutation.

For the first row, take $\pi$ to be the identity.
For the second row, choose a permutation $\pi$ fixing
zero such that
\[
    \pi\tau\pi^{-1}(i)\ne\tau(i)
    \qquad\text{for every }i\in\mathbb Z_r\setminus\{0\}.
\]
Such a permutation can be constructed as follows.
Reversing the cyclic order of the elements in each
cycle of $\tau$ gives a permutation $\pi_0$ fixing
zero and satisfying
\(
    \pi_0\tau\pi_0^{-1}=\tau^{-1}.
\)
For every $i\in\mathbb Z_r$,
\[
    \tau(i)=\tau^{-1}(i)
    \quad\Longleftrightarrow\quad
    3i=0\pmod r.
\]
If $3\nmid r$, the only solution is $i=0$, and
$\pi=\pi_0$ has the required property.
Suppose that $3\mid r$. The two nonzero solutions
$a=r/3$ and $b=2r/3$ form the unique cycle of length
two in $\tau$. Choose a nonzero element
$x\notin\{a,b\}$, let $\eta=(a\,x)$ be the transposition
interchanging $a$ and $x$, and set $\pi=\eta\pi_0$.
Then
\(    \pi\tau\pi^{-1}=\eta\tau^{-1}\eta\).
The two permutations $\eta\tau^{-1}\eta$ and
$\tau^{-1}$ agree outside $\{a,b,x,\tau(x)\}$.
On these four elements their relevant values are
\[
\begin{array}{c|cccc}
    i & a & b & x & \tau(x)\\ \hline
    \tau(i) & b & a & \tau(x) & \tau^2(x)\\
    \eta\tau^{-1}\eta(i)
        & \tau^{-1}(x) & x & b & a
\end{array}
\]
Since the cycle of $\tau$ containing $x$ is disjoint
from $\{a,b\}$, the entries in the two rows differ
in every column. On all other nonzero elements,
$\tau^{-1}$ already differs from $\tau$. This
completes the construction of $\pi$.

For the third row, assign color $i$ to vertex $i$
and color $(i+j)/2$ to the edge $ij$, with all
arithmetic in $\mathbb Z_r$. At each vertex $i$,
the colors on the incident row edges are pairwise
distinct and different from $i$.
In each column, the three vertex colors are pairwise
distinct. The permutations $\tau$ and
$\pi\tau\pi^{-1}$ have no nonzero fixed points and
differ at every nonzero element of $\mathbb Z_r$.
Both therefore differ from the identity on the
column indices.
In column $i$, assign color $i$ to the edge joining
the first two rows. This color is available at both
endpoints by the construction of the row colorings.
Assign two distinct new colors, common to all columns,
to the two edges joining the third row to the first
and second rows, respectively. These assignments
complete a proper total coloring of $G$ with $r+2$
colors.

For $p=r-2$, the counting argument in the proof of
Proposition~\ref{prop:compltprocdt} gives
\[
    |X|\ge p-9=r-11>0,\qquad b\ge p-4=r-6.
\]
Thus, even in the presence of $r-2$ edge-disjoint
perfect matchings, leaving four ordinary colors does
not guarantee a bound independent of $r$ on the number
of neighbors of each vertex of $X$ in $W\cup X$.

By Lemma~\ref{lem:padmisspack}, every $r$-regular graph admits
an admissible packing of $r+1$ matchings. Requiring
each matching to be maximal imposes an additional
constraint. For six-regular graphs, Theorem~\ref{thm:sixfourpack}
guarantees a maximal packing of four matchings.
We conclude by asking whether the corresponding bound
$1+\lceil r/2\rceil$ holds in higher degrees.

\medskip
\noindent
\textbf{Question 1.}
Does every $r$-regular graph with $r\ge7$ admit a
maximal packing of $1+\lceil r/2\rceil$ matchings?

\medskip
\noindent
\textbf{Question 2.} Can such a packing always be chosen to have maximum total size among all admissible packings of the same number of matchings?

\end{document}